\documentclass[11pt,a4paper]{article}
\usepackage{amsmath,amssymb,amsthm}
\usepackage{mathrsfs}
\usepackage{tikz-cd}
\usepackage{graphicx}
\usepackage[a4paper,left=22mm,right=22mm,top=25mm,bottom=25mm]{geometry}
\usepackage{microtype}
\usepackage[hidelinks]{hyperref}
\usepackage{mathtools}
\usepackage{booktabs}
\usepackage{needspace}
\usetikzlibrary{arrows.meta,calc}
\definecolor{flagblue}{RGB}{25,80,127}
\definecolor{flagrust}{RGB}{165,72,37}
\definecolor{flagink}{RGB}{37,44,50}
\tikzset{
  drawing/.style={>=Stealth,line cap=round,line join=round,font=\small},
  outline/.style={draw=flagink,semithick},
  divide/.style={draw=black!57,thin},
  guide/.style={draw=black!52,densely dashed,thin},
  forward/.style={draw=flagblue,line width=1pt},
  backward/.style={draw=flagrust,line width=1pt},
  marking/.style={circle,fill=flagink,inner sep=1.35pt},
  positive/.style={text=flagblue,font=\small},
  negative/.style={text=flagrust,font=\small}
}

\theoremstyle{plain}
\newtheorem*{maintheorem}{Main Theorem}
\newtheorem{theorem}{Theorem}[section]
\newtheorem{proposition}[theorem]{Proposition}
\newtheorem{lemma}[theorem]{Lemma}
\newtheorem{corollary}[theorem]{Corollary}
\theoremstyle{definition}
\newtheorem{definition}[theorem]{Definition}
\newtheorem{example}[theorem]{Example}
\theoremstyle{remark}
\newtheorem{remark}[theorem]{Remark}

\allowdisplaybreaks[2]
\newcommand{\sd}{\operatorname{sd}}
\newcommand{\bdR}{\flat_{\mathrm{dR}}}
\newcommand{\Shape}{\mathop{\mathchoice{\textstyle\intop}{\textstyle\intop}
             {\scriptstyle\intop}{\scriptscriptstyle\intop}}\nolimits}

\newcommand{\B}{\mathbf B}
\newcommand{\ZZ}{\mathbb Z}
\newcommand{\RR}{\mathbb R}
\newcommand{\cZ}{\underline{\ZZ}}
\newcommand{\Disc}{\mathrm{Disc}}
\newcommand{\coDisc}{\mathrm{coDisc}}
\newcommand{\conn}{\mathrm{conn}}
\newcommand{\seqto}[1][]{\xrightarrow{\makebox[1.4em][c]{$\scriptstyle #1$}}}
\newcommand{\classR}{\operatorname{class}_{\RR}}
\newcommand{\Exp}{\operatorname{exp}}
\newcommand{\dlog}{\operatorname{dlog}}
\newcommand{\closed}{\mathrm{closed}}
\newcommand{\Reg}{\mathrm{Reg}}
\newcommand{\dord}{d_{\mathrm{ord}}}
\newcommand{\ddual}{d_{\mathrm{Reg},\vee}}
\newcommand{\dsm}{d_{\mathrm{dR}}}
\newcommand{\LC}{\mathrm{LC}}
\newcommand{\Map}{\operatorname{Map}}
\tikzcdset{arrow style=tikz,diagrams={>=stealth}}

\title{A Unified Formula for Gaussian and Regge Curvature
in Cohesive \(\infty\)-Toposes}

\author{Yuyue Chen\and Jinyi Wang}

\begin{document}

\maketitle
\thispagestyle{plain}

\begin{abstract}
The Gaussian curvature form on Riemannian surfaces and the integrated Regge curvature on piecewise-flat surfaces arise from a common categorical construction in cohesive \(\infty\)-toposes. In each case we start with the metric, construct a circle bundle with its Levi--Civita connection, and apply the curvature morphism. In a local frame this morphism takes the differential of a real connection one-form.

The differential is the exterior derivative on a smooth surface and the coboundary on flags of simplices on a Regge surface. In the latter case a lift of the identity rotation can have nonzero differential. A pushout of abelian sheaves accounts for this ambiguity and defines the action of rotations on connection forms. We prove that the homotopy quotient by this action gives the pullback construction of differential cohomology for the chosen calculus. Evaluation on an oriented dual polygon recovers the angle deficit as a real number, including full turns invisible to holonomy.
\end{abstract}

\tableofcontents

\phantomsection
\addcontentsline{toc}{section}{Introduction}
\section*{Introduction}

The relationship between discrete and smooth curvature has long been studied from an analytic perspective. In their seminal work, Cheeger, M\"uller, and Schrader \cite{CMS} established the convergence of curvature measures of piecewise-flat spaces to those of smooth Riemannian manifolds under suitable approximation hypotheses. More recently, Gawlik \cite{Gawlik} developed high-order approximations of Gaussian curvature using Regge finite elements, and Berchenko-Kogan and Gawlik \cite{BG} extended this approach to the approximation of the Levi--Civita connection and its curvature in two dimensions. A central theme of these works is to relate discrete and smooth curvature through approximation and convergence.

In this paper, we approach this relationship from a categorical perspective. We ask whether discrete and smooth curvature arise from a common underlying categorical structure, independently of any limiting process. More precisely, we ask whether the same abstract construction of curvature can recover both the Gaussian curvature of a smooth surface and the Regge curvature of a piecewise-flat surface, given by the angle deficit at each vertex.

We give an affirmative answer to this question. In both geometries the metric determines a circle connection. \emph{The same construction of the curvature morphism applies in the two cohesive $\infty$-toposes.} The two calculi use different forms and differentials.

In the smooth $\infty$-topos the surface object $X$ is described by smooth maps into a manifold. In the presheaf $\infty$-topos on test posets it is described by monotone maps into the face poset of a triangulation. In each case we construct the composite
\begin{equation}\label{eq:intro-F}
  X\xrightarrow{\ \nabla^{\LC}\ }\B \mathrm{U}(1)_{\conn} \xrightarrow{\ F_{(-)}\ }\Omega^2_{\closed}.
\end{equation}
The middle object classifies bundles with connection for the circle group $\mathrm{U}(1)$. The metric determines the first map, which classifies the Levi--Civita connection. The second map assigns to any circle connection its curvature, a closed real two-form. Its construction uses only the circle and the differential calculus in the ambient topos.

\paragraph{Two geometries.}
An oriented Riemannian surface $(M,g)$ has a circle bundle of positive orthonormal frames. A local frame is a section of this bundle over an open set. It gives a positively oriented orthonormal basis of each tangent plane there. Evaluating the curvature form on this basis gives the Gaussian curvature at the point.

A \emph{triangulated surface} $K$ is a simplicial complex whose realization is a surface. A \emph{Regge metric} $\ell$ assigns positive lengths to its edges subject to the strict triangle inequalities in each face. Gluing the resulting Euclidean triangles isometrically along common edges gives a \emph{Regge surface} $(K,\ell)$. A vertex $v$, an incident edge $e$ and a triangle $f$ containing $e$ determine a flag $[v<e<f]$. Such flags index the small triangles of the barycentric subdivision. A two-form assigns a real number to each such flag. We will show that the signed sum of the curvature form over the small triangles surrounding $v$ gives the angle deficit, the difference between $2\pi$ and the total angle around $v$.

\paragraph{The angle of a parallel vector.}
Choose a frame and measure angles from its first vector. Along a smooth curve a parallel unit vector has a coordinate angle. Its rate of change is the value of the connection one-form on the velocity of the curve. On a Regge surface we can unfold adjacent triangles into a plane and keep the vector constant in that plane. The connection one-form now gives a real angular increment on each oriented edge of the subdivision. A cone of total angle $4\pi$ illustrates why we keep the real increment. Transport around its vertex gives the identity rotation, as on a flat disk, although the two angle deficits differ by a full turn.

\paragraph{A change of frame.}
Rotating the frame through $\phi$ decreases the coordinate angle of the vector by $\phi$. If a one-form $A$ describes the connection in the first frame, then $A-d\phi$ describes it in the rotated frame. On a smooth chart $d\phi$ is the exterior derivative. On an edge it is the final value of $\phi$ minus its initial value. In both cases $d^2=0$, so the curvature is independent of this choice of frame,
\[
                         d(A-d\phi)=dA .
\]

The rotation determines the angle only up to full turns. On a connected smooth chart two choices differ by a constant multiple of $2\pi$. At the endpoints of an edge these multiples can be chosen independently. We must therefore specify which one-forms describe the same connection even in a fixed frame. Only then can we let rotations act on its description.

\paragraph{Conventions.}
For objects $T,Y$ in an $\infty$-topos $\mathbf H$, write $Y(T)$ for the space of morphisms $T\to Y$. Throughout the article, ``$/$'' denotes the homotopy quotient of an action. For a subgroup acting by translations this gives the usual sheaf of cosets. For an action with stabilizers their elements give automorphisms in the quotient.

\pdfbookmark[2]{Main Theorem}{intro-main-theorem}
\phantomsection
\begin{maintheorem}[Unification of Gaussian and Regge curvature]
\label{th:main}
Let $\mathbf H$ be a cohesive $\infty$-topos over spaces with flat modality $\flat$. Choose abelian sheaves $\RR$ and $\mathrm{U}(1)$ whose groups of global points are the ordinary real line and circle. Assume the counit $\flat \mathrm{U}(1)\to \mathrm{U}(1)$ is monic. Let $\Exp\colon\RR\to \mathrm{U}(1)$ be a surjective morphism of abelian sheaves\footnote{A morphism of sheaves of sets is surjective if it is an effective epimorphism. Thus every section of the target lifts after passage to a cover of its domain. A global lift is not required.} inducing $t\mapsto e^{it}$ on global points. Choose an exact sequence in $\mathbf H$
\[
  0\seqto\flat\RR\seqto[\epsilon_{\RR}]\RR \seqto[d]\Omega^1\seqto[d]\Omega^2_{\closed}\seqto 0
\]
of abelian sheaves, with $\epsilon_{\RR}$ the counit.

Let $d\ker(\Exp)$ be the image of $\ker(\Exp)\hookrightarrow\RR\xrightarrow{d}\Omega^1$. Write $\rho\colon\Omega^1\to\Omega^1_{\conn}=\Omega^1/d\ker(\Exp)$ for the quotient by this subgroup of translations. There is a unique homomorphism $\dlog\colon\mathrm{U}(1)\to\Omega^1_{\conn}$ with $\dlog\circ\Exp=\rho\circ d$. Translation by $-\dlog$ defines a right action on $\Omega^1_{\conn}$. The homotopy quotient by this action has two natural maps
\[
  \B \mathrm{U}(1)\xleftarrow{\ \mathrm{forget}\ } \underbrace{\Omega^1_{\conn}/\mathrm{U}(1)}_{\B \mathrm{U}(1)_{\conn}} \xrightarrow{\ F_{(-)}\ }\Omega^2_{\closed}.
\]
For every object $X$ of $\mathbf H$, a map $\nabla\colon X\to\B \mathrm{U}(1)_{\conn}$ amounts to a right circle torsor $p\colon E\to X$ with an equivariant map $E\to\Omega^1_{\conn}$. The first projection classifies $E$. To compute the second, let $V$ be an object of $\mathbf H$, let $u\colon V\to X$ be a morphism, and let $\sigma\colon V\to E$ be a frame, so $p\circ\sigma=u$. If the image of $\sigma$ is represented by a one-form $A_\sigma\in\Omega^1(V)$, then
\[
          u^*(F_{(-)}\circ\nabla)=dA_\sigma .
\]
Together these projections exhibit $\B \mathrm{U}(1)_{\conn}$ as the pullback \eqref{eq:sch} for the chosen calculus.

\smallskip\noindent
\textup{(i) Riemannian surfaces.} For an oriented Riemannian surface $(M,g)$ the metric and vanishing torsion specify $\nabla^{\LC}_g$ on its bundle of positive orthonormal frames in the smooth $\infty$-topos $\mathbf H_{\mathrm{sm}}$. Write $K_g$ for Gaussian curvature and $d\mu_g$ for the oriented area form.

\smallskip\noindent
\textup{(ii) Regge surfaces.} For a locally finite oriented Regge surface $(K,\ell)$ without boundary let $P$ be its poset of nonempty faces. In the presheaf $\infty$-topos $\mathbf H_{\mathrm{ord}}$ on test posets, unfolding triangles and linearly rescaling the circle of rays at each vertex to a full turn specify $\nabla^{\LC}_\ell$ on $P$ up to isomorphism. Write $\sd(v^\vee)$ for the signed sum of flags in the positive dual polygon at $v$, $\alpha_{f,v}$ for the angle of the face $f$ at $v$, and $\varepsilon_v$ for the integrated Regge curvature (angle deficit) at $v$.

In these two calculi, the same curvature construction \eqref{eq:intro-F} recovers the Gaussian curvature form and the integrated Regge curvature, respectively:
\begin{equation}\label{eq:answers}
 \boxed{\begin{aligned} F_{(-)}\circ\nabla^{\LC}_g &= K_g\,d\mu_g,\\
 \bigl(F_{(-)}\circ\nabla^{\LC}_\ell\bigr) \bigl(\sd(v^\vee)\bigr) &= \varepsilon_v = 2\pi-\sum_{f\ni v}\alpha_{f,v}.
 \end{aligned}}
\end{equation}
\end{maintheorem}

\begin{proof}
The pushout in Section~\ref{sec:connection} constructs the sheaf of forms in a fixed frame and the action of rotations. Since $d^2=0$, the differential factors through $\rho$ and is invariant under that action. Proposition~\ref{prop:local} describes maps to $\Omega^1_{\conn}/\mathrm{U}(1)$ by torsors with equivariant maps. Proposition~\ref{prop:schreiber} identifies this same homotopy quotient with the curvature pullback.

Sections~\ref{sec:smooth} and~\ref{sec:order} construct the connections from the metrics. Theorems~\ref{th:smooth} and~\ref{th:regge} compute their curvatures by differentiating the frame form and by summing the two signed flags of each corner, respectively.
\end{proof}

\section{Differential calculi in cohesive \texorpdfstring{$\infty$}{infinity}-toposes}
\label{sec:resolution}

Take two choices of a unit reference vector on a patch of a surface. The rotation from the first to the second has an angle defined up to full turns. To differentiate this angle we must know which real functions are available and when two of them describe the same rotation. We specify these data in a cohesive $\infty$-topos so that we can answer both questions for smooth surfaces and for triangulations.

\subsection{Cohesion and the constant objects}\label{sec:cohesion}

Let $\mathbf H$ be a cohesive $\infty$-topos over the $\infty$-category $\mathsf{Spaces}$ of spaces. Write $*$ for its terminal object.

\paragraph{Assumptions on the topos.}
We use the following assumptions on the global sections functor $\Gamma X=\Map_{\mathbf H}(*,X)$. It belongs to a string of adjunctions
\[
 \Pi\dashv\Disc\dashv\Gamma\dashv\coDisc,\qquad
 \begin{aligned}
    \Pi,\Gamma&\colon\mathbf H\longrightarrow\mathsf{Spaces},\\
    \Disc,\coDisc&\colon\mathsf{Spaces}\longrightarrow\mathbf H .
 \end{aligned}
\]
The functors $\Disc$ and $\coDisc$ are fully faithful, and $\Pi$ preserves finite products \cite[Definition~3.4.1 and Remark~3.4.2]{Sch}. An object is \emph{discrete} if it is of the form $\Disc S$ for a space $S$, possibly with higher homotopy groups. We write $\cZ=\Disc(\ZZ)$ for the constant integer sheaf.

\paragraph{The shape, flat and sharp modalities.}
The adjunctions define three modalities on $\mathbf H$ \cite[Definition~3.4.4 and Remark~3.4.5]{Sch}. For $X$ in $\mathbf H$ we write
\[
   \Shape X=\Disc(\Pi X),\qquad \flat X=\Disc(\Gamma X),\qquad \sharp X=\coDisc(\Gamma X).
\]
We call $\Shape X$ the \emph{shape} of $X$. Thus $\Pi X$ is a space and $\Shape X$ is the corresponding discrete object in $\mathbf H$. We can recover the space as $\Gamma(\Shape X)$. The adjunctions above give $\Shape\dashv\flat\dashv\sharp$. Indeed,
\[
\begin{aligned}
 \Map_{\mathbf H}(\Shape X,Y) &\simeq\Map_{\mathsf{Spaces}}(\Pi X,\Gamma Y) \simeq\Map_{\mathbf H}(X,\flat Y),\\
 \Map_{\mathbf H}(\flat X,Y) &\simeq\Map_{\mathsf{Spaces}}(\Gamma X,\Gamma Y) \simeq\Map_{\mathbf H}(X,\sharp Y).
\end{aligned}
\]

The unit of $\Pi\dashv\Disc$ and the counit of $\Disc\dashv\Gamma$ give natural maps
\[
            \flat X\seqto[\epsilon_X] X \seqto[\eta_X]\Shape X .
\]
We call $\eta_X$ the \emph{shape unit}. For every space $S$, precomposition with $\eta_X$ gives an equivalence
\[
 \Map_{\mathbf H}(\Shape X,\Disc S) \xrightarrow[\ \eta_X^*\ ]{\ \sim\ } \Map_{\mathbf H}(X,\Disc S).
\]
Indeed both spaces are naturally $\Map_{\mathsf{Spaces}}(\Pi X,S)$ by full faithfulness and adjunction. Dually, every map from a discrete object to $X$ factors through $\epsilon_X$ with a contractible space of choices. Both maps are equivalences when $X$ is discrete. The flat modality is the comonad of $\Disc\dashv\Gamma$. It is idempotent since $\flat X$ is discrete. Likewise $\Shape(\Shape X)\simeq\Shape X$ and $\Shape(\flat X)\simeq\flat X$.

Shape preserves colimits because it is a left adjoint. It preserves finite products because both $\Pi$ and $\Disc$ do. We will use preservation of colimits to compute the shape of the face poset in Section~\ref{sec:stars}. We do not assume preservation of pullbacks.

\paragraph{Exactness of abelian sheaves.}
By an abelian sheaf we mean a $0$-truncated abelian group object of $\mathbf H$. Here $0$-truncated means that its sections over every object form a set. A sequence of abelian sheaves
\[
      0\seqto A\seqto E\seqto[p] C\seqto 0
\]
is exact if $A$ is the fiber of $p$ over zero and $p$ is surjective. This means that each section of $C$ over an object $T$ lifts to $E$ on a cover of $T$. A family covers $T$ if the map from its coproduct to $T$ is an effective epimorphism.

\subsection{Real functions and differential forms}\label{sec:real-data}

\paragraph{The additive real line.}
Cohesion specifies the modalities. We now supply the coefficients and the differentials used in our construction. In $\mathbf H$ choose an abelian sheaf $\RR$ and fix an isomorphism of ordinary abelian groups
\[
                    \Gamma\RR\cong(\RR,+).
\]
On the right $\RR$ is the usual set of real numbers. In $\mathbf H$ we reserve $\RR=\Omega^0$ for the chosen object of functions. For any object $X$ the adjunction $\Shape\dashv\flat$ and the counit $\epsilon_{\RR}$ give
\[
 \Map_{\mathbf H}(\Shape X,\RR) \simeq \Map_{\mathbf H}(X,\flat\RR) \longrightarrow \Map_{\mathbf H}(X,\RR)=\Omega^0(X).
\]
Under this equivalence the map is precomposition with $\eta_X$. In fact a map $\Shape X\to\RR$ is a function from the components of $\Pi X$ to $\Gamma\RR$, since $\Gamma\RR$ is a set. We require $\epsilon_{\RR}$ to be a monomorphism, so this map includes the locally constant functions among all functions of the geometry. This requirement is part of the exactness below.

\begin{definition}[Additive differential calculus]\label{def:forms}
An additive differential calculus through degree two on $\RR$ is an exact sequence of abelian sheaves in $\mathbf H$
\begin{equation}\label{eq:resolution}
 0\seqto\flat\RR\seqto[\epsilon_{\RR}]\RR \seqto[d]\Omega^1\seqto[d]\Omega^2_{\closed}\seqto 0 .
\end{equation}
Write $\Omega^k_{\closed}$ for the object of closed real $k$-forms. In degree two it is part of the given data. In degree one we put $\Omega^1_{\closed}=\ker(d\colon\Omega^1\to\Omega^2_{\closed})$. We write $\Omega^k(X)$ and $\Omega^k_{\closed}(X)$ for the sets of sections over $X$, so $\Omega^2_{\closed}(X)=\Map_{\mathbf H}(X,\Omega^2_{\closed})$.
\end{definition}

For a function $\phi$ and a one-form $A$ on $X$, exactness implies $d(A-d\phi)=dA$. Conversely, two one-forms with equal differential differ locally by $-d\phi$, and the choice of $\phi$ is unique up to a locally constant function. Every closed two-form is locally $dA$. These local primitives need not glue to a single real one-form on $X$.

The additive calculus is extra data. It requires neither a product of forms nor a modality for infinitesimal neighborhoods. On a smooth surface the two differentials are exterior derivatives. On the face poset they are alternating sums over the faces of a flag.

\subsection{The circle and its periods}\label{sec:circle}
Choose an abelian sheaf $\mathrm{U}(1)$ with the ordinary circle as its group of global sections, and a homomorphism $\Exp\colon\RR\to \mathrm{U}(1)$ which induces $t\mapsto e^{it}$ on global sections. We write $e^{i\phi}$ for $\Exp(\phi)$ in $\mathbf H$. This notation uses only the chosen homomorphism. We make two further assumptions.
\begin{enumerate}
 \item The morphism $\Exp$ is surjective. Thus for any rotation $g\colon X\to \mathrm{U}(1)$ we can choose a cover of $X$ on which $g$ has a real angle.
 \item The counit $\epsilon_{\mathrm{U}(1)}\colon\flat \mathrm{U}(1)\to \mathrm{U}(1)$ is monic, so locally constant rotations form a subsheaf.
\end{enumerate}

Surjectivity lets us compute changes of frame in local angles. The second hypothesis will identify locally constant rotations with the kernel of the action in Section~\ref{sec:comparison}.

\paragraph{The exponential sequence on constants.}
Because we measure angles in radians, the map induced by $\Exp$ on global sections is the usual surjection $t\mapsto e^{it}$ with kernel $2\pi\ZZ$. We first translate this exact sequence of ordinary groups into one of constant sheaves in $\mathbf H$. We can then compare its kernel with the sheaf of all periods.

Both $\Disc$ and $\Gamma$ have a left and a right adjoint. Thus each preserves limits and colimits, as does their composite $\flat=\Disc\,\Gamma$. In particular they preserve kernels, which are pullbacks along the zero section. They also preserve effective epimorphisms. Indeed, an effective epimorphism $p\colon E\to C$ exhibits $C$ as the geometric realization of its \v{C}ech nerve \cite[Definition~2.3.3]{Sch}. In degree $n$ this nerve consists of $n+1$ copies of $E$ fibered over $C$. Preserving the pullbacks preserves the nerve, and preserving its realization gives the assertion. In particular $\Disc$ takes an ordinary short exact sequence of abelian groups to a short exact sequence of abelian sheaves, and $\flat$ preserves short exact sequences in $\mathbf H$.

Applying $\Disc$ to the ordinary exponential sequence gives the upper row of the diagram of exact sequences
\begin{equation}\label{eq:flatexp}
 \begin{tikzcd}[column sep=2.2em,row sep=2.25em]
  0\arrow[r]&\cZ\arrow[r,"2\pi"]\arrow[d,hook,"{n\mapsto 2\pi n}"']&
   \flat\RR\arrow[r,"\flat\Exp"]\arrow[d,hook,"\epsilon_{\RR}"']&
   \flat \mathrm{U}(1)\arrow[r]\arrow[d,hook,"\epsilon_{\mathrm{U}(1)}"']&0\\
  0\arrow[r]&\ker(\Exp)\arrow[r,hook]&
   \RR\arrow[r,"\Exp"']&\mathrm{U}(1)\arrow[r]&0 .
 \end{tikzcd}
\end{equation}
The surjectivity of $\Exp$ gives exactness of the lower row. Naturality of the counit gives the commutative square on the right and hence the map on kernels on the left. In particular every locally constant rotation lifts, on a cover of its domain, to a locally constant real angle.

\paragraph{The full sheaf of periods.}
A period on $X$ is a function $\lambda\colon X\to\RR$ with $\Exp(\lambda)=1$. The locally constant periods form the intersection
\begin{equation}\label{eq:constant-periods}
    \ker(\Exp)\cap\ker(d\colon\RR\to\Omega^1) = 2\pi\cZ \qquad\text{inside }\RR .
\end{equation}
Indeed, by \eqref{eq:resolution} a function killed by $d$ is of the form $\epsilon_{\RR}(t)$ for a section $t$ of $\flat\RR$. Naturality gives
\[
    \Exp(\epsilon_{\RR}(t)) =\epsilon_{\mathrm{U}(1)}\bigl((\flat\Exp)(t)\bigr).
\]
Since $\epsilon_{\mathrm{U}(1)}$ is monic, the right side is the identity precisely when $(\flat\Exp)(t)=1$. Now apply \eqref{eq:flatexp}.

\paragraph{Two lifts of one rotation.}
Let $\phi,\phi'\colon X\to\RR$ be two angles for the same rotation $X\to \mathrm{U}(1)$. Their difference $\lambda=\phi'-\phi$ is a period. If $A\in\Omega^1(X)$ measures the change of the angle of a vector, the two choices of rotating reference direction give forms whose difference is
\[
              (A-d\phi')-(A-d\phi)=-d\lambda .
\]
On a smooth chart a period is continuous and takes values in $2\pi\ZZ$, so it is locally constant and $d\lambda=0$. On a test poset choose two comparable elements $x<y$. The function $\lambda$ that is $2\pi$ at $y$ and zero elsewhere is a period, yet $(d\lambda)[x<y]=2\pi$. Thus two angle lifts of the same rotation can give distinct real one-forms. Their differentials agree since $d^2\lambda=0$.

Every period lifts the identity rotation. For the identity to act trivially we must identify $A$ with $A-d\lambda$. By \eqref{eq:constant-periods}, the periods inducing the zero translation are precisely the locally constant ones. We therefore divide by the \emph{image} of the periods under $d$. Section~\ref{sec:connection} proves that this suffices. Corollary~\ref{cor:full-turn} shows why adding a full turn on just one edge can still change the curvature.

\section{Circle connections and the universal curvature morphism}
\label{sec:curvature}

A local frame is a section of a circle bundle over a chosen domain. We construct the sheaf of connection forms in a fixed frame and the action of changes of frame by a single pushout. The differential then gives the same curvature in every frame. We use this fact to compare the resulting classifying object with the pullback in differential cohomology.

\subsection{Connection forms and changes of frame}\label{sec:connection}

In this subsection and Section~\ref{sec:localforms} let $\mathbf H$ be any $\infty$-topos. We need a complex of abelian sheaves $\RR\xrightarrow{d}\Omega^1\xrightarrow{d}\Omega^2_{\closed}$ and a surjective morphism $\Exp\colon\RR\to \mathrm{U}(1)$ of abelian sheaves. In particular $d^2=0$. We return to the full hypotheses of Section~\ref{sec:resolution} in Section~\ref{sec:comparison}.

\paragraph{Connection forms in a fixed frame.}
Form the following pushout in the \emph{ordinary abelian category} of $0$-truncated abelian group objects of $\mathbf H$.
\begin{equation}\label{eq:form-pushout}
\begin{tikzcd}[column sep=4.5em,row sep=1.9em]
 \RR\arrow[r,"-d"]\arrow[d,"\Exp"']&
     \Omega^1\arrow[d,"\rho"]\\
 \mathrm{U}(1)\arrow[r,"{-\dlog}"']&
     \Omega^1_{\conn}\arrow[ul,phantom,"\ulcorner",very near start]
\end{tikzcd}
\end{equation}
The map $\rho$ assigns a class to each one-form. We denote the negative of the lower arrow by $\dlog$, the real logarithmic derivative. Commutativity gives $\dlog\circ\Exp=\rho\circ d$. We use the lower arrow itself to change frames, since a positive rotation of the frame decreases the coordinate angle of a vector.

To see what the pushout does to one-forms, let $h\colon\Omega^1\to Y$ be a homomorphism of abelian sheaves. Extending $h$ across $\rho$ amounts to factoring $-h\circ d$ through $\Exp$. Since $\Exp$ is the cokernel of its kernel, the factorization is unique if it exists, and it exists precisely when $h$ kills the image $d\ker(\Exp)$. This is the universal property of the quotient sheaf
\begin{equation}\label{eq:framed}
            \Omega^1_{\conn}\cong\Omega^1/d\ker(\Exp).
\end{equation}
In particular $\rho$ is surjective. The translation action of the subgroup $d\ker(\Exp)$ is free. Its action groupoid is the \v{C}ech nerve of $\rho$, since two forms with the same image differ by a unique section of that subgroup. Thus its homotopy quotient is also the sheaf \eqref{eq:framed}.

\paragraph{Changes of frame.}
The lower arrow in \eqref{eq:form-pushout} is a homomorphism. It therefore defines a right action
\begin{equation}\label{eq:action}
  \Omega^1_{\conn}\times\mathrm{U}(1)\longrightarrow\Omega^1_{\conn}, \qquad (a,g)\longmapsto a\cdot g=a-\dlog(g).
\end{equation}
This construction requires neither an angle for $g$ nor a representative for $a$.

\begin{definition}[Circle bundles with connection]\label{def:quotient}
For the action \eqref{eq:action} put
\begin{equation}\label{eq:quotient}
        \boxed{\B \mathrm{U}(1)_{\conn}:=\Omega^1_{\conn}/\mathrm{U}(1).}
\end{equation}
A circle bundle with connection on $X$ is a morphism $\nabla\colon X\to\B \mathrm{U}(1)_{\conn}$.
\end{definition}

Here we take the homotopy quotient in $\mathbf H$, keeping the automorphisms given by rotations in $\ker(\dlog)$. For any right circle action on $Y$ we realize the action groupoid with arrows $y\cdot g\to y$ labelled by $g$. A chain of $n$ arrows is specified by its target and the $n$ rotations, so the object in degree $n$ is $Y\times\mathrm{U}(1)^n$.

\paragraph{The two projections.}
Write $\B \mathrm{U}(1)=*/\mathrm{U}(1)$ for the delooping of the circle. The equivariant map $\Omega^1_{\conn}\to *$ induces the left arrow in
\begin{equation}\label{eq:projections}
 \B \mathrm{U}(1)\xleftarrow{\ \mathrm{forget}\ }\B \mathrm{U}(1)_{\conn} \xrightarrow{\ F_{(-)}\ }\Omega^2_{\closed}.
\end{equation}
For the right arrow, consider the maps $d\colon\Omega^1\to \Omega^2_{\closed}$ and $0\colon\mathrm{U}(1)\to\Omega^2_{\closed}$. They agree on $\RR$ in \eqref{eq:form-pushout} because $d^2=0$. The pushout therefore induces a unique differential $d\colon\Omega^1_{\conn}\to\Omega^2_{\closed}$ with
\[
               d\circ\rho=d,\qquad d\circ\dlog=0 .
\]
The second identity makes this differential invariant under \eqref{eq:action}. Hence applying $d$ to the form in each degree of the action groupoid gives compatible maps to $\Omega^2_{\closed}$. Their realization is the \emph{universal curvature morphism} $F_{(-)}$.

For a one-form $A$ write $[A]=\rho(A)$ and let $\nabla_A$ be its image in \eqref{eq:quotient}. The first identity gives the commutative triangle
\begin{equation}\label{eq:triangle}
 \begin{tikzcd}[column sep=3.5em,row sep=1.8em]
  \Omega^1\arrow[rr,"{A\mapsto\nabla_A}"]\arrow[dr,"d"']&&
         \B \mathrm{U}(1)_{\conn}\arrow[dl,"F_{(-)}"]\\
       &\Omega^2_{\closed}.&
 \end{tikzcd}
\end{equation}
Thus $F_{\nabla_A}=dA$. More generally we put $F_\nabla=F_{(-)}\circ\nabla$ for every connection $\nabla$. We next show why this local calculation suffices on a nontrivial bundle.

\subsection{Connections on a given circle bundle}\label{sec:localforms}

\paragraph{Torsors and frames.}
A right circle torsor $p\colon E\to X$ is locally a copy of $X\times \mathrm{U}(1)$ with its right translation action. For any object $V$ of $\mathbf H$ and morphism $u\colon V\to X$, a \emph{frame over $u$} is a lift $\sigma\colon V\to E$ of $u$ through $p$. Equivalently it is a section of $V\times_X E\to V$. It gives the trivialization $(x,g)\mapsto(x,\sigma(x)g)$ of that pullback.

We construct the classifying map of $p\colon E\to X$ \cite[Theorem~3.17]{NSS}. The morphism
\[
 E\times \mathrm{U}(1)\longrightarrow E\times_X E,\qquad (s,g)\longmapsto(s,sg)
\]
is an equivalence, as is seen in a local frame. The pair $(s,sg)$ records the target and source of the arrow labelled by $g$. Iterating the equivalence identifies the action groupoid with the \v{C}ech nerve of $E\to X$. The projection is an effective epimorphism because frames exist locally. Its nerve realizes to $X$. Thus $E/\mathrm{U}(1)\simeq X$, and $E\to *$ induces the classifying map $u_E\colon X\to\B \mathrm{U}(1)$.

Conversely $*\to\B \mathrm{U}(1)$ is the universal torsor. Indeed groupoid objects in an $\infty$-topos are effective, meaning that the groupoid is the \v{C}ech nerve of the map from its objects to its realization. Here this gives $*\times_{\B \mathrm{U}(1)}*\simeq \mathrm{U}(1)$. Pulling back $*\to\B \mathrm{U}(1)$ along $u_E$ recovers $E$. In a frame the classifying map is constant at the basepoint and its pullback is the trivial torsor. On a double intersection the two trivializations differ by the rotation supplied by $E\times_X E\simeq E\times \mathrm{U}(1)$. They therefore glue to $E$.

For later use, a path between two maps $X\to\B \mathrm{U}(1)$ amounts to an isomorphism between their torsors. In frames both are rotations on $X$, since a loop at the basepoint of $\B \mathrm{U}(1)$ is a section of $\mathrm{U}(1)$. Changing the two frames acts by composition on the two ends in both descriptions. Hence the identification holds by descent. The same argument applies to any sheaf of groups in place of $\mathrm{U}(1)$.

\paragraph{The lift of a frame bundle.}
Fix a torsor $p\colon E\to X$ with classifying map $u_E\colon X\to\B \mathrm{U}(1)$. A \emph{connection on $E$} is a lift $\nabla$ of $u_E$ through $\mathrm{forget}$, including an identification $\mathrm{forget}\circ\nabla\simeq u_E$. Our two constructions from a metric will have the form
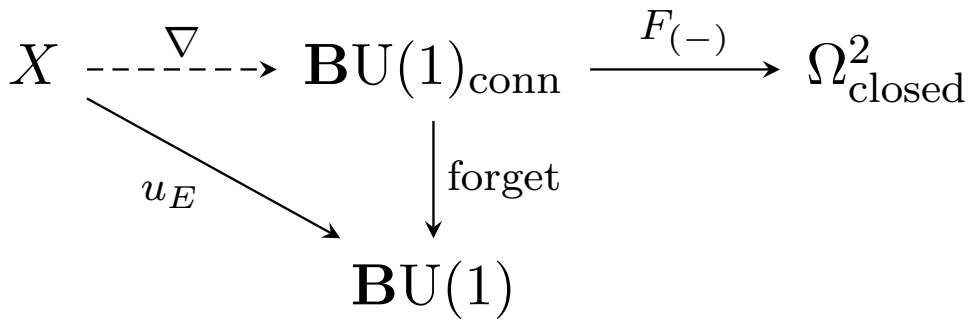
\[
 \begin{tikzcd}[column sep=3.3em,row sep=2em]
 X\arrow[dr,"u_E"']\arrow[r,dashed,"\nabla"]&
 \B \mathrm{U}(1)_{\conn}\arrow[d,"\mathrm{forget}"]
        \arrow[r,"F_{(-)}"]&\Omega^2_{\closed}\\
 &\B \mathrm{U}(1)&
 \end{tikzcd}
\]

\begin{proposition}[Local connection forms]\label{prop:local}
Under the assumptions of Section~\ref{sec:connection}, a connection on $E$ is equivalently a right equivariant map
\begin{equation}\label{eq:equivariant}
                      E\longrightarrow\Omega^1_{\conn}.
\end{equation}
Choose a cover $(u_i\colon V_i\to X)$ and frames $\sigma_i\colon V_i\to E$ over $u_i$. Write $g_{ij}$ for the rotation on $V_i\times_X V_j$ defined by $\sigma_j=\sigma_i g_{ij}$. The map amounts to sections $a_i\in\Omega^1_{\conn}(V_i)$ with $a_j=a_i-\dlog(g_{ij})$ on overlaps. In local representatives $a_i=[A_i]$ this reads
\begin{equation}\label{eq:law}
     [A_j]=[A_i-d\phi_{ij}] \qquad\text{wherever}\qquad g_{ij}=\Exp(\phi_{ij}) .
\end{equation}
The differentials $dA_i$ glue to $F_\nabla$.
\end{proposition}
\begin{proof}
For any right circle action on a sheaf $Y$, there is a pullback
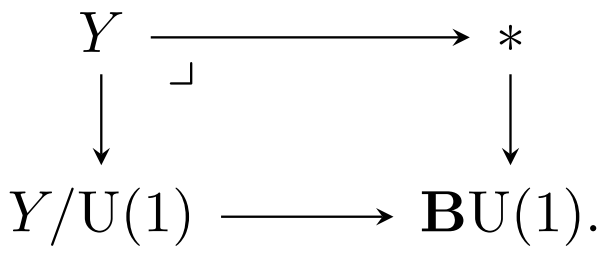
\[
 \begin{tikzcd}[column sep=3em,row sep=1.6em]
 Y\arrow[r]\arrow[d]\arrow[dr,phantom,"\lrcorner",very near start]&
       *\arrow[d]\\
 Y/\mathrm{U}(1)\arrow[r]&\B \mathrm{U}(1).
 \end{tikzcd}
\]
Indeed, by effectiveness, the left vertical map is an effective epimorphism and
\[
          Y\times_{Y/\mathrm{U}(1)}Y\simeq Y\times \mathrm{U}(1)
\]
by the action and projection. Over $Y$ the diagonal is a frame and the displayed equivalence trivializes the pullback of the left vertical map. This map is therefore a circle torsor. The bottom arrow classifies it by the preceding construction, which gives the square \cite[Example~4.4]{NSS}.

A lift $X\to Y/\mathrm{U}(1)$ pulls this torsor back to $E$ and gives an equivariant map $E\to Y$. Conversely such a map induces $X\simeq E/\mathrm{U}(1)\to Y/\mathrm{U}(1)$ over $\B \mathrm{U}(1)$. These constructions are inverse in a frame, where the square describes both by a section of $Y$. The identifications commute with changes of frame, so descent proves the equivalence over $X$ \cite[Proposition~4.17 and Corollary~4.18]{NSS}.

Take $Y=\Omega^1_{\conn}$. An equivariant map with value $a_i$ at $\sigma_i$ has value $a_i\cdot g$ at $\sigma_i g$. Thus the overlap condition is precisely agreement of the local maps. It suffices for gluing since $Y$ is a sheaf of sets. Surjectivity of $\rho$ and $\Exp$ gives representatives and angles locally, and $\dlog\circ\Exp=\rho\circ d$ then gives \eqref{eq:law}. By \eqref{eq:triangle} the curvature there is $dA_i$. Invariance gives agreement on overlaps.
\end{proof}

In particular $\nabla_A$ has the trivial underlying torsor with a specified frame. An isomorphism between two bundles with connection is an equivariant isomorphism of their torsors intertwining \eqref{eq:equivariant}. Indeed a path of classifying maps gives such an isomorphism by pullback, and the converse follows by descent in frames. For a fixed torsor the equivariant maps form a set because $\Omega^1_{\conn}$ is a sheaf of sets. As the torsors form a groupoid, so do the connections.

\subsection{The pullback description of a connection}\label{sec:comparison}

Return to the cohesive $\infty$-topos and exact calculus of Section~\ref{sec:resolution}. A connection compares two torsors, one formed from frames modulo locally constant rotations and one from primitives modulo differentials of periods. We first identify their common structure group.

\begin{lemma}\label{lem:circle-primitives}
The pushout \eqref{eq:form-pushout} fits into a commutative diagram of abelian sheaves with exact rows.
\begin{equation}\label{eq:circle-primitives}
\begin{tikzcd}[column sep=2.5em,row sep=2.1em]
 0\arrow[r]&\flat\RR\arrow[r,hook,"\epsilon_{\RR}"]
                   \arrow[d,"\flat\Exp"']&
 \RR\arrow[r,"-d"]\arrow[d,"\Exp"']&
 \Omega^1\arrow[r,"d"]\arrow[d,"\rho"]&
 \Omega^2_{\closed}\arrow[r]\arrow[d,"\mathrm{id}"]&0\\
 0\arrow[r]&\flat\mathrm{U}(1)\arrow[r,hook,"\epsilon_{\mathrm{U}(1)}"']&
 \mathrm{U}(1)\arrow[r,"{-\dlog}"']&
 \Omega^1_{\conn}\arrow[r,"d"']&\Omega^2_{\closed}\arrow[r]&0
\end{tikzcd}
\end{equation}
In particular the stabilizer of every form class under \eqref{eq:action} is $\flat\mathrm{U}(1)$.
\end{lemma}
\begin{proof}
The top row is \eqref{eq:resolution} with the middle map negated. The left square commutes by naturality of the counit. The other squares commute by construction.

To compute the kernel of the lower middle map, write the pushout as a cokernel. This gives the right exact sequence
\[
 \RR\xrightarrow{\ (\Exp,d)\ }\mathrm{U}(1)\oplus\Omega^1 \xrightarrow{\ (-\dlog,\,\rho)\ }\Omega^1_{\conn}\longrightarrow 0 .
\]
Pull back the image of $(\Exp,d)$ along the inclusion of $\mathrm{U}(1)$ as the first summand. This image is the kernel of $(-\dlog,\rho)$, so its pullback is $\ker(\dlog)$. We can also pull back before taking the image, since surjections and monomorphisms of sheaves are stable under pullback. The pullback of $(\Exp,d)$ is the restriction of $\Exp$ to $\ker d=\flat\RR$. Its image is $\flat\mathrm{U}(1)$ by \eqref{eq:flatexp}. This proves the stabilizer assertion since the action is by translations.

A map from the pushout killing $-\dlog$ is precisely a map from $\Omega^1$ killing $-d$. Hence these arrows have the same cokernel. By the top row it is $\Omega^2_{\closed}$, and the induced map is the lower differential. This proves exactness.
\end{proof}

\paragraph{The torsor of primitives.}
By the lower row of \eqref{eq:circle-primitives}, $-\dlog$ identifies $\mathrm{U}(1)/\flat\mathrm{U}(1)$ with the kernel of the surjection $d\colon\Omega^1_{\conn}\to\Omega^2_{\closed}$. Translation by this kernel acts freely and transitively on each fiber. Thus $d$ is a torsor, and its pullback along a closed two-form $F\colon X\to\Omega^2_{\closed}$ is the torsor of primitives of $F$ modulo differentials of periods. Write
\begin{equation}\label{eq:iota}
  \iota\colon\Omega^2_{\closed} \longrightarrow\B\bigl(\mathrm{U}(1)/\flat \mathrm{U}(1)\bigr)
\end{equation}
for the classifying map of $d$.

\paragraph{The map associated to a bundle.}
For a pointed object $Y$ write $\bdR Y=*\times_Y\flat Y$ for the fiber of the counit \cite[Definition~3.9.12]{Sch}. Take $Y=\B^2\mathrm{U}(1)$, the delooping of $\B\mathrm{U}(1)$. Form this fiber and then the fiber of its projection to $\flat Y$. Both squares below are pullbacks, so the outer rectangle is a pullback. This gives the upper left entry $*\times_Y *\simeq\B\mathrm{U}(1)$.
\[
\begin{tikzcd}[row sep=1.6em,column sep=3.5em]
 \B \mathrm{U}(1)\arrow[r]\arrow[d,"\theta_{\B \mathrm{U}(1)}"']
       \arrow[dr,phantom,"\lrcorner",very near start]& *\arrow[d]\\
 \bdR\B^2 \mathrm{U}(1)\arrow[r]\arrow[d]
       \arrow[dr,phantom,"\lrcorner",very near start]&
 \flat\B^2 \mathrm{U}(1)\arrow[d,"\epsilon_{\B^2 \mathrm{U}(1)}"]\\
 *\arrow[r]&\B^2 \mathrm{U}(1).
\end{tikzcd}
\]

\paragraph{The quotient of the frame bundle.}
The map $\theta_{\B\mathrm{U}(1)}$ in the preceding diagram is Schreiber's universal curvature characteristic for the circle \cite[Definitions~3.9.29 and~3.9.32]{Sch}. We claim that it classifies the quotient of a bundle by locally constant rotations. For the quotient homomorphism $q\colon\mathrm{U}(1)\to\mathrm{U}(1)/\flat\mathrm{U}(1)$, we first have
\[
\bdR\B\mathrm{U}(1) \simeq \mathrm{U}(1)/\flat\mathrm{U}(1).
\]
Delooping once more gives
\begin{equation}\label{eq:universal}
 \bdR\B^2\mathrm{U}(1) \simeq \B\bigl(\bdR\B\mathrm{U}(1)\bigr) \simeq \B\bigl(\mathrm{U}(1)/\flat\mathrm{U}(1)\bigr), \qquad \theta_{\B\mathrm{U}(1)}\simeq\B q .
\end{equation}
Indeed $\flat$ preserves products and geometric realizations by Section~\ref{sec:circle}. It therefore commutes with delooping, and the counit here is $\B^2\epsilon_{\mathrm{U}(1)}$. The fiber of $\B\epsilon_{\mathrm{U}(1)}$ is $\mathrm{U}(1)/\flat \mathrm{U}(1)$. To see this, a point of that fiber is a $\flat \mathrm{U}(1)$-torsor with a trivialization after extension to $\mathrm{U}(1)$. Extension here means using the same transition maps in the larger group. The trivialization embeds the given torsor in the trivial circle bundle. Locally, its image is the coset of any one of its frames under $\flat \mathrm{U}(1)$. These cosets agree on overlaps and define a section of $\mathrm{U}(1)/\flat \mathrm{U}(1)$. Conversely such a section recovers the embedded torsor by pulling back $q$. The map from the loop object $\mathrm{U}(1)$ sends a change of trivialization to its coset, so it is $q$.

Looping the fiber of $\B^2\epsilon_{\mathrm{U}(1)}$ gives the preceding fiber, since loops and fibers are pullbacks. To recover the fiber itself we check that it is connected. A point of the fiber over $X$ consists of a map $X\to\B^2\flat \mathrm{U}(1)$ and a trivialization of its composite with $\B^2\epsilon_{\mathrm{U}(1)}$. Locally the first map is constant at the basepoint since its target is a delooping. The remaining path is then a loop in $\B^2 \mathrm{U}(1)$, hence a section of $\B \mathrm{U}(1)$, which is again locally equivalent to the basepoint. A connected pointed object is the delooping of its loop object, since the \v{C}ech nerve of its basepoint realizes to it. Applying this construction also to the looped boundary map $q$ proves \eqref{eq:universal}.

\begin{proposition}[The curvature pullback]\label{prop:schreiber}
Under the hypotheses of Section~\ref{sec:resolution}, the projections \eqref{eq:projections} give a pullback square in $\mathbf H$
\begin{equation}\label{eq:sch}
 \begin{tikzcd}[column sep=5em,row sep=2em]
 \Omega^1_{\conn}/\mathrm{U}(1)
     \arrow[r,"F_{(-)}"]\arrow[d,"\mathrm{forget}"']
     \arrow[dr,phantom,"\lrcorner",very near start]&
 \Omega^2_{\closed}\arrow[d,"\iota"]\\
 \B \mathrm{U}(1)\arrow[r,"\theta_{\B \mathrm{U}(1)}"']&
     \bdR\B^2 \mathrm{U}(1).
 \end{tikzcd}
\end{equation}
The right map uses \eqref{eq:iota} and \eqref{eq:universal}.
\end{proposition}
\begin{proof}
Map an arbitrary $X$ into the proposed pullback. The bottom map sends a circle torsor $E\to X$ to $E/\flat \mathrm{U}(1)$, since applying $q$ to its transitions gives those of the quotient. The right map sends a closed form $F$ to the pullback of $d\colon\Omega^1_{\conn}\to\Omega^2_{\closed}$ along $F$. The required path between the classifying maps is an isomorphism
\[
 E/\flat \mathrm{U}(1)\xrightarrow{\ \sim\ } X\times_{\Omega^2_{\closed}}\Omega^1_{\conn}.
\]
An equivariant map $E\to\Omega^1_{\conn}$ gives $F$ by applying $d$ and descending along $E\to X$. It factors through the quotient by the stabilizer and gives the displayed isomorphism, since an equivariant map of torsors is an isomorphism in each local frame. Conversely, compose the quotient map with this isomorphism and project to $\Omega^1_{\conn}$. The constructions are inverse, respect isomorphisms and commute with pullback in $X$. Proposition~\ref{prop:local} and Yoneda now give the square with both projections as claimed.
\end{proof}

In this form the square is Schreiber's construction \cite[Definition~3.9.35]{Sch}. We have specified the map from closed forms by the torsor of primitives of the chosen calculus. The proof requires no universal characterization of that map among all possible choices of closed forms \cite[Definition~3.9.34]{Sch}.

\section{The smooth Levi--Civita connection}\label{sec:smooth}

Here we construct $\nabla^{\LC}_g$ in \eqref{eq:intro-F} from a Riemannian metric $g$ by giving an equivariant map on oriented orthonormal frames. The hemisphere illustrates why the choice of a frame extending across a disk matters for the real curvature integral. We will use this observation at a cone point. Section~\ref{sec:common} evaluates the curvature for arbitrary $g$.

\subsection{The smooth circle and differential forms}

Let $\mathbf H_{\mathrm{sm}}$ be the $\infty$-topos of sheaves of spaces on nonempty convex Euclidean open sets, with smooth maps and covers by convex open subsets. A Hausdorff second countable manifold $M$ defines the sheaf $U\mapsto C^\infty(U,M)$, again denoted by $M$. Appendix~\ref{sec:sites} proves cohesion, identifies constants and shows that $\Shape M\simeq\Disc(|M|)$, where $|M|$ denotes the homotopy type of the manifold.

The real line is the Yoneda image of the ordinary line. The circle is the sheaf of smooth plots of the circle. Thus on each convex test $U$,
\[
 \RR(U)=C^\infty(U,\RR),\qquad \mathrm{U}(1)(U)=C^\infty(U,\mathrm{U}(1)).
\]
Their global points are the usual groups. The counits of $\flat$ include constant functions and hence are monic. The pointwise exponential induces the usual exponential on global points. Every smooth circle-valued map on $U$ lifts to a real angle, since $U$ is contractible and the exponential is a covering map. A lift is smooth by the local inverses. Two lifts differ by $2\pi n$ for a fixed $n\in\ZZ$ since $U$ is connected. This gives the exact sequence in $\mathbf H_{\mathrm{sm}}$
\begin{equation}\label{eq:smexp}
 0\seqto\cZ\seqto[2\pi]\RR\seqto[\Exp] \mathrm{U}(1)\seqto 0 .
\end{equation}

Thus the angle lifts in the local frame formula \eqref{eq:law} exist on each test. We now specify the differential.

\paragraph{The smooth resolution.}
Take $\Omega^k(U)$ to be the smooth alternating $k$-forms on $U$ and $d=\dsm$ the exterior differential. Pullback of forms commutes with $d$, and the local coefficients of a form glue uniquely, so these are sheaves and maps of sheaves. To check \eqref{eq:resolution} on a test $U$, fix $a\in U$ and put $H(t,x)=a+t(x-a)$. Write the pullback of a form $\omega$ along $H$ as $dt\wedge\eta_t+\xi_t$, where the forms $\eta_t,\xi_t$ involve only directions in $U$. Define $h\omega=\int_0^1\eta_t\,dt$. The $dt$ component of $d(H^*\omega)$ is $\partial_t\xi_t-d\eta_t$. Integration gives
\[
              dh\omega+hd\omega=\omega-H(0,-)^*\omega.
\]
In positive degree the last term vanishes. In degree zero the kernel of $d$ consists of constants because $U$ is connected. Thus every closed positive-degree form on a test has the primitive $h\omega$. This proves \eqref{eq:resolution}, since exactness of sheaves can be tested locally on the site.

By \eqref{eq:smexp} the periods are locally constant. Their differentials vanish, and \eqref{eq:framed} becomes
\[
                  \Omega^1_{\conn}=\Omega^1 .
\]
For a smooth rotation $g=e^{i\phi}$ on $U$, the pushout \eqref{eq:form-pushout} therefore gives the ordinary real logarithmic derivative $\dlog(g)=\dsm\phi=\frac{1}{i}g^{-1}\dsm g$. The last equality follows by differentiating $e^{i\phi}$.

\paragraph{Forms on the surface.}
A map $M\to\Omega^k$ assigns each plot $a\colon U\to M$ a form $\omega_a$ with $\omega_{a\circ b}=b^*\omega_a$ for smooth maps $b$ between tests. Restricting this identity to convex domains in chart overlaps shows that the chart forms glue to a smooth form $\omega$ on $M$. Every plot locally factors through charts, so $\omega_a=a^*\omega$. Conversely, these pullbacks define the map of sheaves. Since pullback commutes with $d$, the differential in \eqref{eq:triangle} is the ordinary exterior differential.

\subsection{The connection determined by a Riemannian metric}\label{sec:metricframe}

\paragraph{From sheaves to smooth bundles.}
We are now in $\mathbf H_{\mathrm{sm}}$, and the base $M$ is an ordinary smooth manifold viewed through its smooth plots. A $\mathrm{U}(1)$-torsor over $M$ in this topos gives a smooth principal circle bundle. Indeed, restrict to each coordinate chart and cover it by convex tests. On a test the local sections of the torsor exist after an open refinement by the meaning of effective epimorphism for this topology. Choosing them gives smooth circle-valued transition functions. Gluing the products of the open sets with the circle constructs the bundle. Conversely a smooth bundle has local frames, so its sheaf of plots is such a torsor. The two constructions agree on the same local frames and hence are inverse by descent. The same argument for maps between bundles identifies their isomorphisms.

A local unit frame identifies the associated Hermitian line with $\mathbb C$ in each fiber. Since $d\ker(\Exp)=0$ by \eqref{eq:smexp}, the classes in Proposition~\ref{prop:local} are smooth one-forms. We check that their change of frame law is the one for unitary covariant derivatives. In a unit frame $\sigma$ a unitary covariant derivative has the expression
\begin{equation}\label{eq:unitary}
        \nabla(\sigma z)=\sigma\bigl(\dsm z-iA_\sigma z\bigr)
\end{equation}
for a complex-valued function $z$ and a real one-form $A_\sigma$. Indeed the Leibniz rule determines the derivative by its value on $\sigma$, and compatibility with the Hermitian metric makes the coefficient of that value purely imaginary. We write it as $-iA_\sigma$ to measure the angle of a parallel vector. Under $\sigma\mapsto\sigma e^{i\phi}$, the coordinate of a fixed section changes to $e^{-i\phi}z$. Substitution gives $A_{\sigma e^{i\phi}}=A_\sigma-\dsm\phi$. Conversely this law glues \eqref{eq:unitary} to a unitary covariant derivative. This is the law \eqref{eq:law}, so the two descriptions are equivalent. A parallel section along a curve $\gamma$ satisfies $\dot z=iA_\sigma(\dot\gamma)z$. Thus the integral of $A_\sigma$ gives the real increment of its angle in the frame, and $\exp(i\int_\gamma A_\sigma)$ gives the transport multiplier.

\paragraph{The connection determined by the metric.}
Now take the circle bundle of positive orthonormal frames on $(M,g)$. Rotation through $\pi/2$ makes each tangent plane a complex line. In a frame $\sigma=(E_1,E_2)$ we have $E_2=iE_1$. Metric compatibility makes the connection matrix skew-symmetric, so every metric connection has the form
\begin{equation}\label{eq:metric-frame}
        \nabla E_1=-A E_2,\qquad \nabla E_2=A E_1 .
\end{equation}
The vanishing of torsion means $\nabla_X Y-\nabla_Y X=[X,Y]$ for vector fields $X,Y$. The difference of the two sides is tensorial and alternating. Evaluating on $E_1,E_2$ reduces the condition to
\[
             A(E_1)E_1+A(E_2)E_2=[E_1,E_2].
\]
Thus $A=A_\sigma$ is the metric dual of $[E_1,E_2]$. With this choice \eqref{eq:metric-frame} defines a metric connection of zero torsion. Uniqueness makes these covariant derivatives agree on overlaps. By \eqref{eq:unitary} their forms therefore satisfy \eqref{eq:law}.

\paragraph{The equivariant map.}
Write $\operatorname{Fr}^+_g(M)\to M$ for the bundle of positive orthonormal frames. The calculation gives a morphism of sheaves
\[
 \operatorname{Fr}^+_g(M)\longrightarrow\Omega^1_{\conn}, \qquad \sigma=(E_1,E_2)\longmapsto A_\sigma=g([E_1,E_2],-)
\]
in frames over open subsets of $M$. To interpret the map on all plots, take a plot in the frame bundle lying over $a\colon U\to M$. Locally express its frame as $(a^*\sigma)e^{i\phi}$ and assign to it $a^*A_\sigma-d\phi$. The change of frame law makes this independent of $\sigma$ and of the angle lift. The formula commutes with pullback along maps of tests. This proves naturality and equivariance.

By Proposition~\ref{prop:local} we have constructed the lift
\begin{equation}\label{eq:smoothLC}
       \nabla^{\LC}_g\colon M\longrightarrow \Omega^1_{\conn}/\mathrm{U}(1)=\B \mathrm{U}(1)_{\conn}
\end{equation}
of the classifying map of $\operatorname{Fr}^+_g(M)$. In the frame $\sigma$ its curvature is $\dsm A_\sigma$ by \eqref{eq:triangle}.

\subsection{A full turn on the hemisphere}\label{sec:sphere}

On the round unit sphere, transport around the equator is the identity, yet the integral of curvature over the northern hemisphere is $2\pi$. The distinction appears when we apply Stokes' theorem. The connection form used on the boundary must come from a frame on the whole disk.

\begin{figure}[!htb]
\centering
\begin{tikzpicture}[drawing,scale=1.28]
  \foreach \x/\w in {-3.16/1,3.16/0}{
    \begin{scope}[xshift=\x cm]
      \fill[flagblue!4] (0,0) circle (1.42);
      \draw[outline] (0,0) circle (1.42);
      \draw[guide] (-1.42,0)--(1.42,0) (0,-1.42)--(0,1.42);
      \draw[outline,->] (0:.75) arc[start angle=0,end angle=60,radius=.75];
      \node at (30:.46) {$\lambda$};
      \foreach \a in {0,45,...,315}{
        \ifnum\w=0
          \draw[forward,->] (\a:1.42)--++(.57,0);
        \else
          \draw[backward,->] (\a:1.42)--++({\w*\a}:.57);
        \fi
        \node[marking] at (\a:1.42) {};
      }
      \ifnum\w=0
        \draw[forward,->] (0,0)--(.57,0);
        \node[marking] at (0,0) {};
        \node at (0,-2.22) {Northern frame $\sigma_N$};
      \else
        \node at (0,-2.22) {Polar frame $\sigma$};
      \fi
    \end{scope}
  }
\end{tikzpicture}
\caption{First frame directions on the equator in the coordinate $z$. Rotating the polar frame back through the longitude gives the frame on the right. Its first direction extends to the center.}
\label{fig:sphere}
\end{figure}
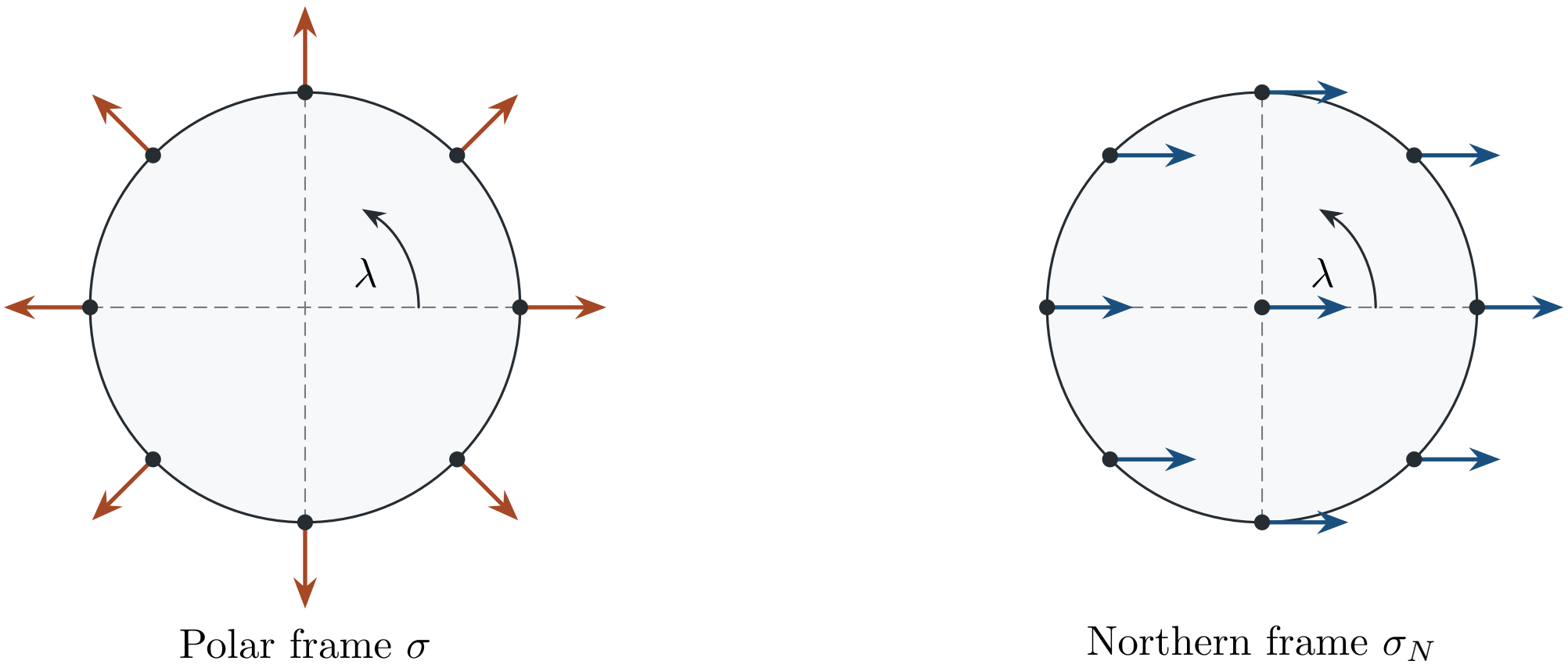

Let $\theta$ be colatitude and $\lambda$ longitude. For the metric $g=d\theta^2+\sin^2\theta\,d\lambda^2$ the polar frame away from the north pole and its connection form are
\[
    \sigma=\bigl(\partial_\theta,(\sin\theta)^{-1}\partial_\lambda\bigr), \qquad A_\sigma=-\cos\theta\,d\lambda .
\]
Indeed the bracket of the two vectors is $-\cot\theta$ times the second, and its metric dual gives $A_\sigma$. Along the equator this form vanishes. In the conformal coordinate $z=\tan(\theta/2)e^{i\lambda}$ the first vector points radially outward and winds once around the pole. Rotating the frame back gives $\sigma_N=\sigma e^{-i\lambda}$, whose first direction in the $z$-plane is constant. Thus $\sigma_N$ extends smoothly across the pole (Figure~\ref{fig:sphere}).

Using local longitudes in \eqref{eq:law} gives $A_{\sigma_N}=A_\sigma+d\lambda=(1-\cos\theta)d\lambda$. The positively oriented boundary of the northern hemisphere $D$ runs in the direction of increasing longitude. Hence
\[
 \int_D F_{\nabla^{\LC}_g} =\int_D dA_{\sigma_N} =\int_{\partial D} A_{\sigma_N} =\int_0^{2\pi}d\lambda=2\pi .
\]
The increments $0$ and $2\pi$ give the same holonomy. The extending frame gives the real curvature integral. At a Regge vertex we will likewise rotate the radial frame back by one turn, now distributed over the total angle of the cone.

\section{The Levi--Civita connection of a Regge surface}\label{sec:order}

We now construct $\nabla^{\LC}_\ell$ in \eqref{eq:intro-F}. The triangulation determines the calculus on flags. The metric supplies frames and angular increments, which we will glue by Proposition~\ref{prop:local}.

\subsection{A triangle and its six flags}\label{sec:flags}

Let $K$ be a locally finite oriented triangulated surface without boundary. Its face poset $P$ consists of the nonempty simplices ordered by inclusion. A \emph{flag of degree $k$} in a poset $U$ is a strict chain
\[
                         [x_0<x_1<\cdots<x_k].
\]
These flags are the simplices of the order complex, with realization $|U|$. Each comparison $x<y$ gives an edge $[x<y]$ directed from $x$ to $y$, even when another element lies between them. Its reverse is written $-[x<y]$.

For $U=P$, place each simplex at its barycenter. A vertex $v$ stays at $v$, an edge $e$ gives its midpoint $m_e$, and a face $f$ gives its barycenter $p_f$. The edges are
\[
\begin{array}{c@{\qquad}c@{\qquad}c}
 [v<e] & [e<f] & [v<f]\\
 v\longrightarrow m_e & m_e\longrightarrow p_f & v\longrightarrow p_f .
\end{array}
\]
The edge $[v<f]$ joins $v$ to $p_f$ directly. The other two edges together give the route through $m_e$.

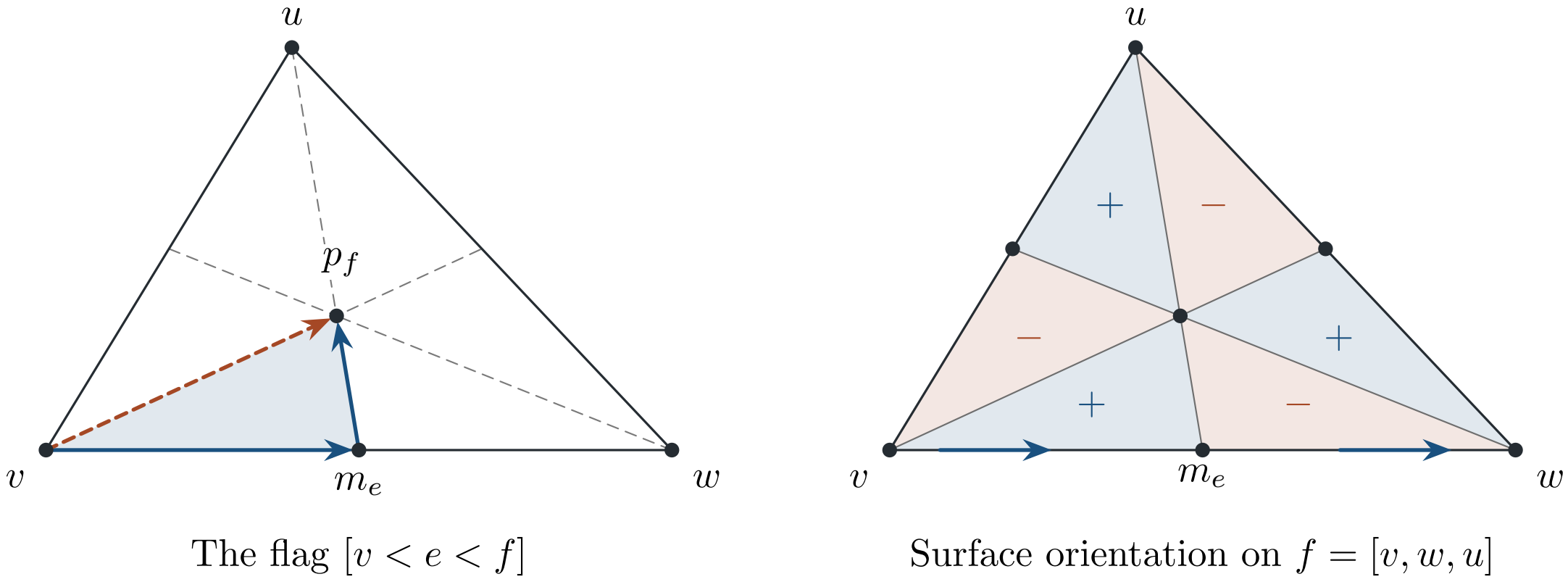
\begin{figure}[htb]
\centering
\begin{tikzpicture}[drawing,scale=1.02]
\foreach \shift in {0,7.55}{
\begin{scope}[xshift=\shift cm]
  \coordinate (v) at (0,0);
  \coordinate (w) at (5.6,0);
  \coordinate (u) at (2.2,3.6);
  \coordinate (m) at (2.8,0);
  \coordinate (j) at (3.9,1.8);
  \coordinate (k) at (1.1,1.8);
  \coordinate (p) at (2.6,1.2);
  \ifdim\shift pt=0pt
    \fill[flagblue!13] (v)--(m)--(p)--cycle;
    \draw[guide] (u)--(p) (k)--(p)--(j) (w)--(p);
    \draw[outline] (v)--(w)--(u)--cycle;
    \draw[forward,->,shorten >=1.5pt] (v)--(m);
    \draw[forward,->,shorten >=1.5pt] (m)--(p);
    \draw[backward,densely dashed,->,shorten >=1.5pt] (v)--(p);
    \node[marking] at (p) {};
    \node[fill=white,inner sep=1pt] at (2.65,1.68) {$p_f$};
    \node[marking,label=below:{$m_e$}] at (m) {};
    \node at (2.8,-.95) {The flag $[v<e<f]$};
  \else
    \foreach \a/\b in {v/m,w/j,u/k}{
      \fill[flagblue!13] (\a)--(\b)--(p)--cycle;
    }
    \foreach \a/\b in {w/m,u/j,v/k}{
      \fill[flagrust!13] (\a)--(\b)--(p)--cycle;
    }
    \draw[outline] (v)--(w)--(u)--cycle;
    \draw[divide] (u)--(m) (v)--(j) (w)--(k);
    \foreach \a/\b in {v/m,w/j,u/k}{
      \path (\a)--(\b) coordinate[midway] (center);
      \node[positive] at ($(center)!.34!(p)$) {$+$};
    }
    \foreach \a/\b in {w/m,u/j,v/k}{
      \path (\a)--(\b) coordinate[midway] (center);
      \node[negative] at ($(center)!.34!(p)$) {$-$};
    }
    \foreach \a in {p,m,j,k}{\node[marking] at (\a) {};}
    \draw[forward,->] (.45,0)--(1.45,0);
    \draw[forward,->] (4.03,0)--(5.03,0);
    \node[below] at (m) {$m_e$};
    \node at (2.8,-.95) {Surface orientation on $f=[v,w,u]$};
  \fi
  \node[marking,label=below left:{$v$}] at (v) {};
  \node[marking,label=below right:{$w$}] at (w) {};
  \node[marking,label=above:{$u$}] at (u) {};
\end{scope}}
\end{tikzpicture}
\caption{An increasing flag fixes an order on the three barycenters. The signs on the right compare this order with the counterclockwise orientation of the face $f$ of $K$. Along $e=[v,w]$ the flags starting at $v$ and at $w$ have opposite signs.}
\label{fig:flags}
\end{figure}

\begin{example}[Counting flags]\label{ex:counts}
The seven nonempty faces of a filled triangle give twelve strict comparisons, six of type $[v<e]$ and three each of types $[e<f]$ and $[v<f]$. The small triangles indexed by its six flags $[v<e<f]$ tile the face as in Figure~\ref{fig:flags}. These subdivisions agree on shared edges, so $|P|$ is the barycentric subdivision of $K$.
\end{example}

For a positively oriented triangle $f=[v,w,u]$, write $e=[v,w]$ and $e'=[u,v]$. Of its six flags, exactly two start at $v$. Their signs in Figure~\ref{fig:flags} give the oriented corner at $v$,
\begin{equation}\label{eq:oriented-corner}
                     [v<e<f]-[v<e'<f].
\end{equation}
Indeed $p_f$ lies to the left of $v\to m_e$ and to the right of $v\to m_{e'}$. We will assemble these corners around $v$.

\subsection{Vertex stars and the cohesive site}\label{sec:stars}

To use local frames we need a cover of $P$ on which one can compute every flag. For a simplex $\sigma$ of $K$ put
\[
       U_\sigma=\{\tau\in P\mid \sigma\subseteq\tau\}.
\]
Every element of a flag contains its smallest face, so the flag lies in $U_v$ for each vertex $v$ of that face. In the Alexandrov topology of upper sets $U_\sigma$ is a principal open set of $P$. Its order complex is a cone with apex $\sigma$, the minimum of $U_\sigma$.

\begin{figure}[!htb]
\centering
\begin{tikzpicture}[drawing,
  rim/.style={draw=flagink!65,densely dashed,line width=.55pt},
  dualpoint/.style={circle,fill=flagblue,inner sep=1.55pt}]
  \begin{scope}[xshift=-5.64cm]
    \coordinate (a) at (-1.90,-1.16);
    \coordinate (b) at (1.90,-1.16);
    \coordinate (c) at (-.24,1.55);
    \coordinate (p) at (barycentric cs:a=1,b=1,c=1);
    \fill[flagink!6] (a)--(b)--(c)--cycle;
    \draw[draw=flagink!26,thin]
        (a)--($(b)!.5!(c)$) (b)--($(a)!.5!(c)$)
        (c)--($(a)!.5!(b)$);
    \draw[rim] (a)--(b)--(c)--cycle;
    \node[dualpoint] at (p) {};
    \node[positive] at ($(p)+(.34,.36)$) {$p_f$};
    \node at (0,-2.02) {$|U_f|$};
  \end{scope}
  \begin{scope}[xshift=-.93cm]
    \coordinate (a) at (0,-1.48);
    \coordinate (b) at (0,1.48);
    \coordinate (l) at (-2.22,.52);
    \coordinate (r) at (2.22,-.39);
    \coordinate (p) at (barycentric cs:a=1,b=1,l=1);
    \coordinate (q) at (barycentric cs:a=1,b=1,r=1);
    \fill[flagink!5] (a)--(l)--(b)--cycle;
    \fill[flagink!9] (a)--(r)--(b)--cycle;
    \draw[rim] (a)--(r)--(b)--(l)--cycle;
    \draw[outline] (a)--(b) node[pos=.8,right] {$e$};
    \draw[forward,->,shorten >=2pt] (0,0)--(p);
    \draw[forward,->,shorten >=2pt] (0,0)--(q);
    \foreach \pt in {p,q}{\node[dualpoint] at (\pt) {};}
    \node[dualpoint] at (0,0) {};
    \node[positive] at ($(p)+(-.17,.36)$) {$p_{f_+}$};
    \node[positive] at ($(q)+(.13,.37)$) {$p_{f_-}$};
    \node[positive] at (-.38,-.34) {$m_e$};
    \node at (0,-2.02) {$|U_e|$};
  \end{scope}
  \begin{scope}[xshift=4.64cm]
    \coordinate (v) at (0,.41);
    \coordinate (a) at (2.54,.62);
    \coordinate (b) at (-.98,1.58);
    \coordinate (c) at (-2.54,-.62);
    \coordinate (d) at (.98,-1.58);
    \foreach \i/\j/\tone in {a/b/14,b/c/8,c/d/3,d/a/10}{
      \coordinate (m\i) at ($(v)!.5!(\i)$);
      \coordinate (p\i) at (barycentric cs:v=1,\i=1,\j=1);
      \fill[flagink!\tone] (v)--(\i)--(\j)--cycle;
    }
    \foreach \i/\j in {a/b,b/c,c/d,d/a}{
      \fill[flagblue!17] (v)--(m\i)--(p\i)--(m\j)--cycle;
      \draw[draw=flagblue!55,thin] (v)--(p\i);
      \draw[outline] (v)--(\i);
      \draw[forward] (m\i)--(p\i)--(m\j);
    }
    \draw[rim] (a)--(b)--(c)--(d)--cycle;
    \foreach \i in {a,b,c,d}{
      \node[dualpoint,inner sep=1.15pt] at (m\i) {};
      \node[dualpoint,inner sep=1.15pt] at (p\i) {};
    }
    \node[marking] at (v) {};
    \node[inner sep=.3pt] at (.31,.075) {$v$};
    \node at (0,-2.02) {$|U_v|$ for $q=4$};
  \end{scope}
\end{tikzpicture}
\caption{The blue dual cells lie inside the open stars. Dashed outer edges are excluded. The two arrows start at $m_e$ in flag order. On the right the four edges from $v$ divide the cone into triangles. The blue octagon joins their barycenters to the midpoints of those four edges.}
\label{fig:stars}
\end{figure}
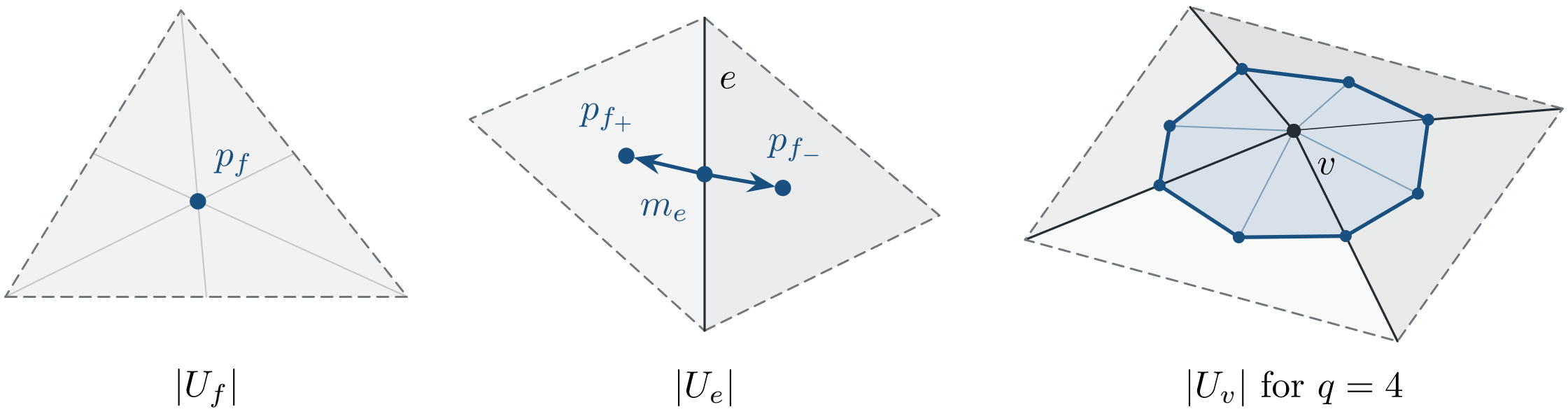

The \emph{open star} of $\sigma$ in $|K|$ consists of points with positive barycentric coordinates at all vertices of $\sigma$. Every barycenter indexed by $U_\sigma$ has this property, so every convex combination along a flag does too. Hence the \emph{closed dual cell} $|U_\sigma|$ lies in this open star (Figure~\ref{fig:stars}).

\begin{example}[Three kinds of stars]\label{ex:stars}
The singleton $U_f$ gives the point $p_f$. For an edge $e$ between $f_-,f_+$, the flags $[e<f_-]$ and $[e<f_+]$ give two segments meeting at $m_e$. If $q$ triangles meet at $v$, the order complex of $U_v\setminus\{v\}$ is a cycle of length $2q$ alternating between midpoints and barycenters. Its cone is the dual polygon $v^\vee=|U_v|$, consisting of $2q$ flags.
\end{example}

\paragraph{The category of tests.}
Take the finite posets $U$ with a minimum $o$ such that either $U$ is a singleton or $|U\setminus\{o\}|$ is homeomorphic to a sphere. Use all monotone maps and write $\mathrm{CombCartSp}$ for the resulting category, taking a small skeleton if needed. Example~\ref{ex:stars} shows that all three kinds of stars are tests. Local finiteness ensures that $U_v$ is finite, and the absence of boundary ensures that the links at edges and vertices are spheres. Equip the category with the topology generated by jointly surjective families of principal upper sets which themselves are tests.

\begin{lemma}\label{lem:regge-topos}
The $\infty$-topos $\mathbf H_{\mathrm{ord}}$ of sheaves of spaces on this site is the presheaf $\infty$-topos. It is cohesive and each representable test $U$ has $\Shape U\simeq *$.
\end{lemma}
\begin{proof}
A principal star containing $o$ is all of $U$. Thus every generating cover contains the identity and generates the maximal sieve. This is the trivial topology, so every presheaf is a sheaf.

To apply the criterion from Section~\ref{sec:tests} we need finite products of tests. The terminal test is the singleton. This is also why we included tests of higher dimensions, since a product of vertex stars need no longer be a surface. Write $\partial U=U\setminus\{o\}$. For a nontrivial test, $|U|$ is a closed ball, the cone on $|\partial U|$. The two projections identify $|U\times V|$ with $|U|\times|V|$. Indeed, express each point of a factor by a chain with positive barycentric weights. Partition $[0,1]$ into successive intervals of these lengths. The common refinement of the two partitions gives a chain of pairs with its weights. This inverts projection and is linear on each region where the endpoints have a fixed order. The formulas coincide when two endpoints agree, so the inverse is continuous.

In a chain avoiding the pair of minima, the least element is nonminimal in at least one coordinate. It stays nonminimal in that coordinate along the chain. Conversely, a chain contained in either factor of the union below omits the pair of minima. It follows that
\[
   |\partial(U\times V)| =(|\partial U|\times|V|)\cup(|U|\times|\partial V|).
\]
For two nontrivial tests this is the boundary sphere of a product of balls. Products with the point preserve every test.

We can now apply the criterion of Section~\ref{sec:tests} with $\mathsf{Test}=\mathrm{CombCartSp}$. All presheaves are sheaves, so this holds in particular for representables, constants and the products indexed by points. A point of a test is any of its elements, since every map from the singleton is monotone. This verifies all the hypotheses of the criterion.
\end{proof}

\paragraph{The surface as an object of the topos.}
In $\mathbf H_{\mathrm{ord}}$ associate to $P$ the presheaf
\[
             U\longmapsto\{\text{monotone maps }U\to P\}.
\]
We denote this presheaf again by $P$. The poset $P$ need not be a test. Its vertex stars are representable, and their inclusions give a cover $\coprod_v U_v\to P$ in $\mathbf H_{\mathrm{ord}}$.

To verify this, let $U$ be a test with minimum $o$ and $a\colon U\to P$ a section over $U$. Each simplex in the image of $a$ contains $a(o)$ by monotonicity. Thus $a$ factors through $U_v$ for every vertex $v$ of $a(o)$. This proves surjectivity on every test. Since pullbacks and geometric realizations of presheaves are computed pointwise, the \v{C}ech diagram realizes to $P$ and we have an effective epimorphism in the topos.

Intersections are also computed pointwise. For a nonempty set of vertices $\{v_0,\ldots,v_j\}$, a map to $P$ lands in their common star exactly when every simplex in its image contains all those vertices. Thus the intersection is empty unless the vertices span a simplex $\sigma$, in which case it is $U_\sigma$. In particular a nonempty double intersection of distinct stars is $U_e$ and a triple intersection is $U_f$. Both are tests.

\paragraph{The shape of the surface.}
Because shape preserves colimits and each nonempty star intersection has contractible shape, we obtain
\begin{equation}\label{eq:Pshape}
                      \Shape P\simeq \Disc(|K|).
\end{equation}
Here $|K|$ is the homotopy type of the geometric realization of $K$. To prove the formula we compute the colimit of the diagram of stars.

Index the nonempty intersections $U_\sigma$ by nonempty faces $\sigma$ of $K$ ordered by reverse inclusion. The structure maps are the corresponding inclusions of stars. For a section $a\colon U\to P$ of a test, the faces through whose stars $a$ factors are the nonempty faces of $a(o)$. Each factorization is unique since star inclusions are monic. The indexing poset of these factorizations has initial object $a(o)$. Its nerve is therefore contractible. This is the fiber over $a$ of the map from the colimit of the diagram of sections to $P(U)$, since the diagram splits over the discrete set $P(U)$. Thus the colimit is $P$.

Applying $\Shape$ replaces each $U_\sigma$ by the terminal object. This colimit of points can be computed in spaces and then sent back by $\Disc$, which preserves colimits. In spaces the colimit is the realization of the nerve of the indexing poset. Reversing the order leaves its realization unchanged, so Example~\ref{ex:counts} identifies it with the barycentric subdivision of $K$. This proves \eqref{eq:Pshape}.

Thus the points of $P$ index individual simplices, whereas its shape records how all these simplices fit together. For example, for the boundary of a tetrahedron $\Gamma P$ consists of $4+6+4=14$ elements and $\Shape P$ is the constant object on the homotopy type of the two-sphere.

\subsection{Functions and differential forms on flags}\label{sec:flagforms}

\paragraph{The real line and circle.}
From here through Section~\ref{sec:trans} we work in the presheaf topos $\mathbf H_{\mathrm{ord}}$ of Lemma~\ref{lem:regge-topos}. On a test $U$ put
\[
 \RR(U)=\Map_{\mathsf{Set}}(U,\RR),\qquad \mathrm{U}(1)(U)=\Map_{\mathsf{Set}}(U,\mathrm{U}(1)).
\]
The right sides use the underlying set of $U$ and the ordinary groups. Restriction is precomposition by monotone maps. Consequently these are the codiscrete objects $\RR\simeq\sharp\flat\RR$ and $\mathrm{U}(1)\simeq\sharp\flat \mathrm{U}(1)$, by the formula for $\coDisc$ in Section~\ref{sec:tests}. Evaluating at the singleton gives the required global groups. The counits of $\flat$ include the constant functions and hence are monomorphisms.

Define $\Exp$ pointwise, so that $\Gamma\Exp(t)=e^{it}$. An angle can be chosen independently at each point of $U$, and an angle exponentiates to $1$ precisely when its value at each point lies in $2\pi\ZZ$. In particular the exponential is surjective on every test and the kernel consists of all integer-valued functions multiplied by $2\pi$. Since the topology is trivial, this proves exactness in $\mathbf H_{\mathrm{ord}}$ of
\begin{equation}\label{eq:regexp}
   0\seqto\sharp\cZ\seqto[2\pi]\RR\seqto[\Exp] \mathrm{U}(1)\seqto 0 .
\end{equation}
The coefficient sequence is the codiscrete exponential sequence used by Myers \cite[\S3.5, p.~45]{Myers}, here written in radians and evaluated on posets. The adjunctions give $\flat\sharp\cZ\simeq\cZ$, so applying $\flat$ indeed recovers \eqref{eq:flatexp}.

\paragraph{The differential.}
A real $k$-form on a test $U$ assigns a real number to each flag of degree $k$. Write $\Omega^k(U)$ for this vector space. Extend forms by linearity to chains, and assign zero to a weakly increasing tuple with a repetition. Pullback along a monotone map now has a simple meaning. Apply the map to the entries, and evaluate the form on the resulting tuple. We use the differential $d=\dord$ given by
\begin{equation}\label{eq:dord}
 (db)[x_0<\cdots<x_{k+1}] =\sum_{j=0}^{k+1}(-1)^j b[x_0<\cdots<\widehat x_j<\cdots<x_{k+1}].
\end{equation}
Here the hat means that the entry is omitted. Equivalently $(db)(c)=b(\partial c)$, where $\partial$ is the alternating boundary on flags and $c$ is a chain. A form on $P$ is a family of forms on $U_v$ agreeing on every intersection, by descent for the cover in Section~\ref{sec:stars}. Every flag of $P$ belongs to some star, and any two choices contain that flag in their intersection. Thus a form on $P$ is exactly an assignment to its flags. There are no flags of degree three in $P$, so all two-forms on this surface are closed. On the full category of tests we must retain the object $\Omega^2_{\closed}=\ker(d\colon\Omega^2\to\Omega^3)$, since tests can have larger dimension.

\begin{example}[Two routes to the barycenter]\label{ex:routes}
Consider the two paths in Figure~\ref{fig:flags} from $v$ to $p_f$. One passes through $m_e$ and the other is the direct segment. For a real one-form $b$ the difference of their increments is the value of $db$ on the flag,
\begin{equation}\label{eq:flag}
          (db)[v<e<f]=b[v<e]+b[e<f]-b[v<f].
\end{equation}
For a function $\phi$ we have $(d\phi)[x<y]=\phi(y)-\phi(x)$. Adding $d\phi$ to $b$ changes both increments by $\phi(f)-\phi(v)$. Thus the difference depends only on the connection in \eqref{eq:triangle}.
\end{example}

\begin{lemma}\label{lem:order-exact}
For the real functions and forms on $\mathrm{CombCartSp}$ above, the order differential is natural under all monotone maps and satisfies $\dord^2=0$. In $\mathbf H_{\mathrm{ord}}$ the resulting sheaves satisfy \eqref{eq:resolution}.
\end{lemma}
\begin{proof}
When a flag remains strict under a monotone map, deleting an entry commutes with applying the map. If its image has an adjacent repetition, the two terms deleting one of these entries cancel in the alternating sum. Every other term is zero by the repetition convention. This proves naturality. Deleting two entries in the two possible orders gives opposite signs, proving $\dord^2=0$.

On a test with minimum $o$ the order complex is a cone. On its augmented chains a contraction sends $1$ to $[o]$ and sends $[x_0<\cdots<x_k]$ to $[o<x_0<\cdots<x_k]$, with repetitions set to zero. If $h$ denotes this operation, deleting the first entry gives the identity term of $\partial h+h\partial$ for flags not starting at $o$. On flags starting at $o$ it is $h\partial$ that supplies the identity. All other terms cancel. Dualizing proves exactness of the augmented cochain complex on this test. In particular any function with zero differential is constant, and every closed real one- or two-form has a primitive. The choice of contraction need not commute with all monotone maps. Exactness is an assertion about the kernels and images of the natural differential. These are computed on each test in a presheaf category, which proves \eqref{eq:resolution}.
\end{proof}

\paragraph{Changes of frame along an edge.}
On a test poset $U$ take a rotation $g\colon U\to \mathrm{U}(1)$ and a representative $b\in\Omega^1(U)$ for the connection form in a frame. Choose a real angle $\phi(x)$ for $g(x)$ at each element $x$ of $U$. The same pushout \eqref{eq:form-pushout} now gives $\dlog(g)=[\dord\phi]$. By \eqref{eq:law}, a representative in the rotated frame has increment on $[x<y]$ given by
\[
                    b[x<y]-\phi(y)+\phi(x).
\]
The endpoint terms express the changes of reference direction at $x$ and $y$. On a path through a third point the two contributions at the intermediate point cancel. In the chosen frame transport along $[x<y]$ multiplies coordinates by $e^{i b[x<y]}$. This multiplier is independent of the representative $b$, since adding the differential of a period changes the increment by an integer multiple of $2\pi$. In the next lemma we use this transport to choose a new frame from its value at a single point.

\begin{lemma}[Radial frames]\label{lem:radial}
Let $U$ be a test with minimum $o$ and $b\in\Omega^1(U)$ a connection form in a chosen frame. Transport the frame at $o$ along every edge $[o<x]$. In the resulting frame there is a unique real representative $A$ with $A[o<x]=0$ for all $x>o$. Its other values are
\begin{equation}\label{eq:radial}
                 A[x<y]=(db)[o<x<y]\qquad(o<x<y).
\end{equation}
\end{lemma}
\begin{proof}
Define $h\in\RR(U)$ by $h(o)=0$ and $h(x)=b[o<x]$ for $x>o$. The frame at $x$ rotates by $e^{ih(x)}$ under this choice of transport. Thus $A=b-dh$ represents the connection in that frame and vanishes on every $[o<x]$. Since $dA=db$, \eqref{eq:flag} on $[o<x<y]$ reduces to \eqref{eq:radial}. It determines every remaining value of $A$.
\end{proof}

On $U_v$ the radial edges join $v$ to the edge midpoints and face barycenters. In the radial frame the difference between the paths of Example~\ref{ex:routes} is therefore the single increment $A[e<f]$. Section~\ref{sec:reggedescent} will construct this frame directly from the metric.

\subsection{Connection forms, edge transport and real lifts}\label{sec:trans}

On a flag $[v<e<f]$ we can compare the two transports from $v$ to $f$ in Example~\ref{ex:routes}. Their ratio is a rotation. We will show that the connection is determined by its edge transports together with a compatible \emph{real} angle for every such comparison.

\paragraph{The underlying torsor.}
In $\mathbf H_{\mathrm{ord}}$ the circle is codiscrete and deloopings are computed on tests. Since delooping preserves finite products, we have
\[
  \B \mathrm{U}(1)\simeq\coDisc\bigl(\B\Gamma \mathrm{U}(1)\bigr),\qquad \Map_{\mathbf H_{\mathrm{ord}}}(P,\B \mathrm{U}(1)) \simeq\Map_{\mathsf{Spaces}}(\Gamma P,\B\Gamma \mathrm{U}(1)).
\]
The second equivalence is $\Gamma\dashv\coDisc$. As $\Gamma P$ is the set of elements of $P$, a bundle is a family of right circle torsors $E_x$, one for each $x\in P$. A frame chooses $\sigma_x\in E_x$ for each $x$. This also applies to any test $U$.

\paragraph{The ambiguity in a fixed frame.}
To recover a connection from the two kinds of data we first determine which changes of a real one-form leave its class unchanged. On a test $U$ the topology is trivial, so the quotient sheaf \eqref{eq:framed} is computed on sections. By \eqref{eq:regexp} the periods are all functions $2\pi z$ with $z\colon U\to\ZZ$. Thus a representative $b\in\Omega^1(U)$ has precisely the ambiguity
\begin{equation}\label{eq:periods}
                    b\sim b+2\pi dz,\qquad z\colon U\to\ZZ .
\end{equation}
On $U_e=\{e,f_-,f_+\}$ take $z(f_+)=1$ and $z(e)=z(f_-)=0$. The function $2\pi z$ exponentiates to the identity everywhere, yet $2\pi dz$ has value $2\pi$ on $[e<f_+]$ and zero on $[e<f_-]$. Thus adding a full turn to just the first of these edges leaves the class unchanged on $U_e$.

Here $U$ is a test. On the whole face poset $P$ a global frame gives a section of $\Omega^1_{\conn}$, which can fail to have a global real representative. We return to this distinction in Section~\ref{sec:bonnet}.

\paragraph{Transport maps and their multipliers.}
Return to a test $U$. In the chosen frame put $F=\dord b$. For $x<y$ in $U$ define a scalar $r_{xy}$ and an equivariant map $\tau_{xy}$ by
\[
  r_{xy}=e^{i b[x<y]}\in\mathrm{U}(1),\qquad \tau_{xy}\colon E_x\longrightarrow E_y,\qquad \tau_{xy}(\sigma_x)=\sigma_y r_{xy}.
\]
The value at $\sigma_x$ determines the map by equivariance. Both $F$ and $r_{xy}$ are independent of the representative by $d^2z=0$ and integrality of $dz$. Replacing each $\sigma_x$ by $\sigma_x g_x$ changes the scalar to $g_y^{-1}r_{xy}g_x$ by \eqref{eq:law}, so the map $\tau_{xy}$ is unchanged. For the reverse path we use the inverse map and multiplier. These are the transport and curvature data of Kn\"oppel and Pinkall \cite[Definition~7, Theorems~6--7 and Remark~9]{KP} in terms of unit circle torsors.

\begin{proposition}[Transport and curvature]\label{prop:pair}
Let $P$ be the face poset of a locally finite triangulated surface without boundary. For \eqref{eq:dord} and \eqref{eq:regexp} in $\mathbf H_{\mathrm{ord}}$, a circle connection on $P$ is equivalently a family of circle torsors $E_x$, equivariant maps $\tau_{xy}\colon E_x\to E_y$ for $x<y$, and a closed real two-form $F$ satisfying, for each flag $[v<e<f]$ and $s\in E_v$,
\begin{equation}\label{eq:compatibility}
      \tau_{ef}\bigl(\tau_{ve}(s)\bigr) =\tau_{vf}(s)\exp\bigl(iF[v<e<f]\bigr).
\end{equation}
For instance, at $s=\sigma_v$ the path through $e$ gives $\sigma_f r_{ef}r_{ve}$, while direct transport gives $\sigma_f r_{vf}$. Thus $F[v<e<f]$ is a real angle from the second result to the first.

An isomorphism is a family of equivariant isomorphisms commuting with transport and preserving $F$. The same equivalence of groupoids holds on a test $U$, using all flags $[x<y<z]$ in \eqref{eq:compatibility}.
\end{proposition}

\begin{proof}
Work first over a test $U$. In frames $\sigma_x,\sigma_y,\sigma_z$, the two routes from $x$ to $z$ have multipliers $r_{xy}r_{yz}$ and $r_{xz}$. Thus \eqref{eq:compatibility} reads
\begin{equation}\label{eq:scalar-compatibility}
             r_{xy}r_{yz}r_{xz}^{-1}=\exp\bigl(iF[x<y<z]\bigr).
\end{equation}
For a representative $b$ this follows by exponentiating \eqref{eq:flag}. Transporting the chosen frames by an isomorphism of connections preserves the form class, hence the multipliers and $F$. This constructs the functor from connections to the data.

Conversely, choose a frame at the minimum $o$ of $U$ and transport it along $[o<x]$ to every other element $x$. In these frames $r_{ox}=1$. Motivated by the radial representative of Lemma~\ref{lem:radial}, set
\[
             b[o<x]=0,\qquad b[x<y]=F[o<x<y]\quad(o<x<y).
\]
By \eqref{eq:scalar-compatibility} the exponential of the second entry is $r_{xy}$. We have $db=F$ on flags starting at $o$. For $o<x<y<z$ the same holds since $dF=0$ gives
\[
   (db)[x<y<z]=F[o<y<z]-F[o<x<z]+F[o<x<y]=F[x<y<z].
\]

If $b'$ gives the same data in these frames, then $b'[o<x]$ is a multiple of $2\pi$. Put $n(o)=0$ and $n(x)=b'[o<x]/(2\pi)$ for $x>o$. The form $b'-2\pi\,dn$ still has differential $F$ and now vanishes on the edges from $o$. By Lemma~\ref{lem:radial} it equals $b$. Thus \eqref{eq:periods} gives a unique class in these frames.

Changing the initial frame rotates all transported frames by the same constant, whose logarithmic derivative vanishes. Uniqueness in arbitrary frames follows from \eqref{eq:law}, since subtracting $d\phi$ transforms the multipliers by the given frame change and preserves $db$. An isomorphism of the data takes transported frames to transported frames. It therefore preserves the connection. This proves the equivalence on $U$.

On the surface, every flag, including every edge, occurs in a vertex star, and all nonempty intersections are tests by Section~\ref{sec:stars}. On an intersection the two reconstructed connections have the same data, hence the same class in any common frame. Proposition~\ref{prop:local} glues them, and the same argument glues their isomorphisms.
\end{proof}

\begin{corollary}[Full turns]\label{cor:full-turn}
Fix the circle torsors and all edge transports on $P$ as in Proposition~\ref{prop:pair}. The curvature of a compatible connection can be changed independently by any integer multiple of $2\pi$ on each flag $[v<e<f]$. These are all the possible changes.
\end{corollary}
\begin{proof}
For fixed transports, \eqref{eq:compatibility} prescribes the exponential of each value of $F$. Any choice of real lifts gives a closed two-form since $P$ has no flags of degree three. Proposition~\ref{prop:pair} realizes every such choice by a connection. Distinct choices give inequivalent connections because an isomorphism preserves curvature.
\end{proof}

To see why the domain matters, compare $U_e$ with $U_v$ for a vertex $v$ of $e$. On $U_v$ let $b$ be zero except for $b[e<f_+]=2\pi$. Every multiplier is $1$, as for the zero form, but
\[
       (db)[v<e<f_+]=0+2\pi-0=2\pi .
\]
Over $U_e$ this same change was $2\pi dz$ in \eqref{eq:periods}. Extending that integer function by zero to $U_v$ also gives $(2\pi dz)[v<f_+]=2\pi$. This extra term cancels the full turn in \eqref{eq:flag}. The single changed entry of $b$ therefore gives a different connection on $U_v$ even though its restriction to $U_e$ represents the zero class.

Conversely, inequivalent connections can have identical curvature, as we will see in Section~\ref{sec:reggedescent} when we determine which connection the flat torus metric selects.

\subsection{The metric and transport between triangles}\label{sec:metric}

We now add a metric to the triangulation of Section~\ref{sec:flags}. Our base in $\mathbf H_{\mathrm{ord}}$ is the face poset $P$, and the differential on its flags is \eqref{eq:dord}.

Following Regge \cite[pp.~558--561]{Regge}, assign positive lengths $\ell_e$ to the edges, subject to the strict triangle inequalities on each face. Gluing the Euclidean triangles along common edges gives the piecewise-flat metric $\ell$. In the terminology of \cite[pp.~1--2]{BG}, this is a piecewise constant Regge metric. The three side lengths of a face $f$ determine its Euclidean angle $\alpha_{f,v}$ at each vertex $v$. The triangles at $v$ form a cone of total angle $S_v$. We will compare our result with the geometric angle deficit $\varepsilon_v$,
\begin{equation}\label{eq:totalangle}
           S_v=\sum_{f\ni v}\alpha_{f,v},\qquad \varepsilon_v=2\pi-S_v .
\end{equation}
The angle $S_v$ is positive and can exceed $2\pi$. Away from the vertices the metric is locally Euclidean. In particular, unfolding two adjacent triangles into one oriented plane gives a canonical isometry of their spaces of directions. A vector is transported by keeping its direction constant in this plane. This is the dual-edge transport used by Crane, Desbrun and Schr\"oder \cite[\S2.2, Fig.~4]{CDS}. The same transport motivates the distributional connection of Berchenko-Kogan and Gawlik \cite[Definition~5.1 and Remark~5.3]{BG}. This gives rotations between faces. To construct a connection on the entire face poset we will measure real angular increments in frames that extend to the vertices.

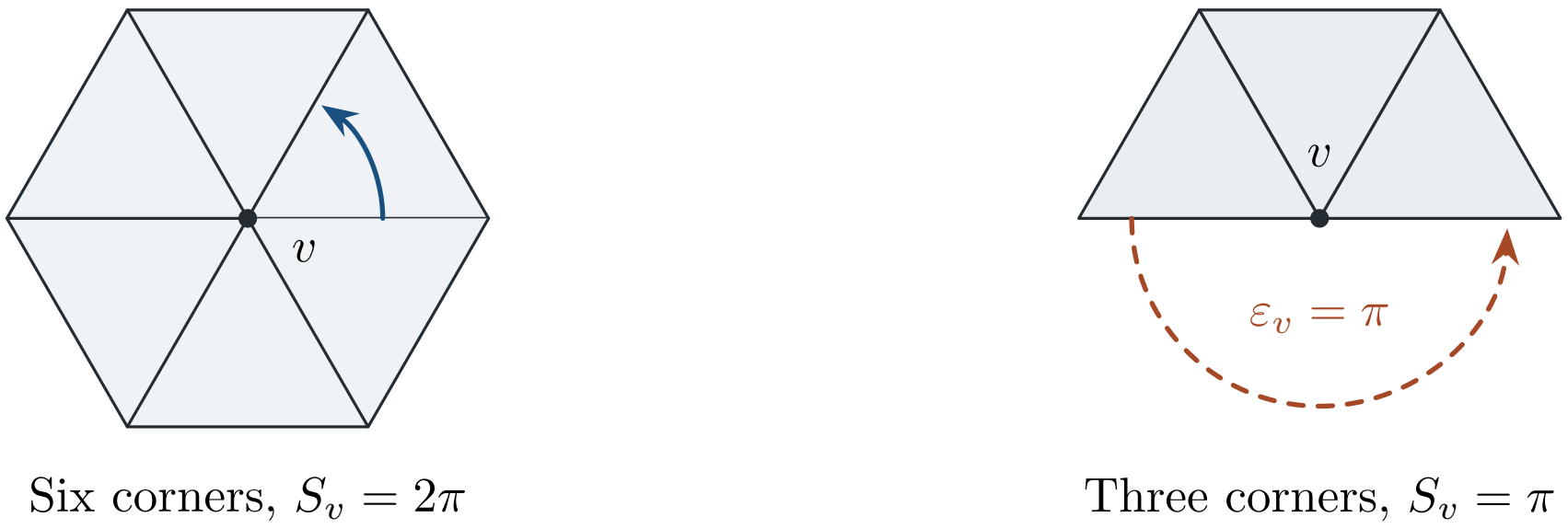
\begin{figure}[htb]
\centering
\begin{tikzpicture}[drawing]
\begin{scope}[xshift=-3.85cm]
  \foreach \a in {0,60,...,300}{
    \fill[flagblue!7] (0,0)--(\a:1.73)--({\a+60}:1.73)--cycle;
    \draw[outline] (0,0)--(\a:1.73)--({\a+60}:1.73);
  }
  \node[marking] at (0,0) {};
  \node at (-30:.47) {$v$};
  \draw[forward,->] (0:.97) arc[start angle=0,end angle=57,radius=.97];
  \node at (0,-2.02) {Six corners, $S_v=2\pi$};
\end{scope}
\begin{scope}[xshift=3.85cm]
  \foreach \a in {0,60,120}{
    \fill[flagblue!10] (0,0)--(\a:1.73)--({\a+60}:1.73)--cycle;
    \draw[outline] (0,0)--(\a:1.73)--({\a+60}:1.73)--cycle;
  }
  \draw[backward,dashed,->] (180:1.35)
     arc[start angle=180,end angle=357,radius=1.35];
  \node[marking] at (0,0) {};
  \node at (90:.45) {$v$};
  \node[negative] at (0,-.72) {$\varepsilon_v=\pi$};
  \node at (0,-2.02) {Three corners, $S_v=\pi$};
\end{scope}
\end{tikzpicture}
\caption{Two developments with equilateral triangles. On the right the extreme rays of the sector are glued to form the star of a regular tetrahedron. The dashed arc measures its deficit.}
\label{fig:flat}
\end{figure}

\begin{example}[Transport around three equilateral corners]
In Figure~\ref{fig:flat} start on the rightmost ray of the half-plane and move around $v$ in the positive direction. A vector parallel to the first ray stays horizontal. At the last ray it points opposite to the outgoing radial direction. After gluing the rays the multiplier is therefore $-1$. With six equilateral corners the vector returns unchanged.

In general the last ray is at angle $S_v$ to the first. Closing the development takes the last ray to the first by the rotation $e^{-iS_v}$. For three corners both $-\pi$ and $\pi$ represent this rotation. The multiplier alone cannot distinguish them.
\end{example}

\paragraph{From transport to real angles.}
Unfolding determines the transport on a loop around $v$. To compute the real curvature using \eqref{eq:triangle} we need a one-form on the entire test $U_v$, including the segments that start at $v$. The hemisphere in Section~\ref{sec:sphere} suggests how to choose the frame in which to measure these increments. We will extend a frame across the center of a disk and use it along every segment of the dual polygon.

\subsection{The frame bundle at a cone point}\label{sec:localframe}

To choose a frame on $U_v$, we first work in a disk around the vertex $v$ of the Regge surface. We will spread the rays of this disk evenly over one full turn and rotate the radial frame back through the resulting angle. As on the hemisphere in Section~\ref{sec:sphere}, the new frame has a first direction that extends to the center.

\begin{figure}[!htb]
\centering
\begin{tikzpicture}[drawing,
  rim/.style={draw=flagink!68,densely dashed,line width=.55pt},
  omitted/.style={circle,draw=flagink!68,fill=white,inner sep=1.35pt},
  dualpoint/.style={circle,fill=flagblue,inner sep=1.32pt}]
  \begin{scope}[xshift=-4.00cm,yshift=-.76cm]
    \coordinate (v) at (0,0);
    \foreach \j in {0,...,4}{
      \coordinate (w\j) at ({60*\j-30}:3.14);
      \coordinate (m\j) at ($(v)!.5!(w\j)$);
    }
    \foreach \i/\j in {0/1,1/2,2/3,3/4}{
      \coordinate (p\i) at (barycentric cs:v=1,w\i=1,w\j=1);
      \fill[flagink!5] (v)--(w\i)--(w\j)--cycle;
      \ifnum\i=0
        \fill[flagblue!27] (v)--(m\i)--(p\i)--(m\j)--cycle;
      \else
        \fill[flagblue!12] (v)--(m\i)--(p\i)--(m\j)--cycle;
      \fi
      \draw[draw=flagblue!60,thin] (v)--(p\i);
      \draw[forward] (m\i)--(p\i)--(m\j);
      \draw[rim] (w\i)--(w\j);
      \node[dualpoint] at (p\i) {};
    }
    \foreach \j in {0,...,4}{
      \draw[outline] (v)--(w\j);
      \node[omitted] at (w\j) {};
      \node[dualpoint] at (m\j) {};
    }
    \foreach \a in {-30,210}{
      \begin{scope}[rotate=\a]
        \draw[outline] (2.26,-.09)--(2.26,.09)
                       (2.34,-.09)--(2.34,.09);
      \end{scope}
    }
    \node[marking,label=below:{$v$}] at (v) {};
    \node[below] at (w0) {$w$};
    \node[below] at (w4) {$w$};
    \node[right] at (w1) {$u$};
    \node at (2.34,.42) {$f$};
  \end{scope}
  \begin{scope}[xshift=1.13cm]
    \coordinate (v) at (0,0);
    \coordinate (w) at (-30:5.04);
    \coordinate (u) at (30:5.04);
    \coordinate (m) at ($(v)!.5!(w)$);
    \coordinate (n) at ($(v)!.5!(u)$);
    \coordinate (a) at ($(w)!.5!(u)$);
    \coordinate (p) at (barycentric cs:v=1,w=1,u=1);
    \coordinate (x) at ($(a)!.5!(p)$);
    \fill[flagink!5] (v)--(w)--(u)--cycle;
    \fill[flagblue!27] (v)--(m)--(p)--(n)--cycle;
    \draw[outline] (w)--(v)--(u);
    \draw[rim] (w)--(u);
    \draw[draw=flagblue!65,thin] (v)--(p);
    \draw[guide] (p)--(a);
    \draw[forward] (m)--(p)--(n);
    \node[omitted,label=below right:{$w$}] at (w) {};
    \node[omitted,label=above right:{$u$}] at (u) {};
    \node[omitted,label=right:{$m_{[w,u]}$}] at (a) {};
    \node[marking,label=left:{$v$}] at (v) {};
    \node[dualpoint,label=below:{$m_e$}] at (m) {};
    \node[dualpoint,label=above:{$m_{e'}$}] at (n) {};
    \node[dualpoint] at (p) {};
    \node[positive] at ($(p)+(-.48,.34)$) {$p_f$};
    \node[circle,fill=flagrust,inner sep=1.6pt] at (x) {};
    \node[negative,above] at (x) {$x$};
  \end{scope}
\end{tikzpicture}
\caption{Four equilateral triangles cut open along $[v,w]$. Gluing the marked rays joins the eight blue segments into the boundary of $v^\vee$. The right panel enlarges the corner of $f=[v,w,u]$ between $e=[v,w]$ and $e'=[u,v]$. The point $x$ lies in the open star and outside $v^\vee$.}
\label{fig:open-star}
\end{figure}
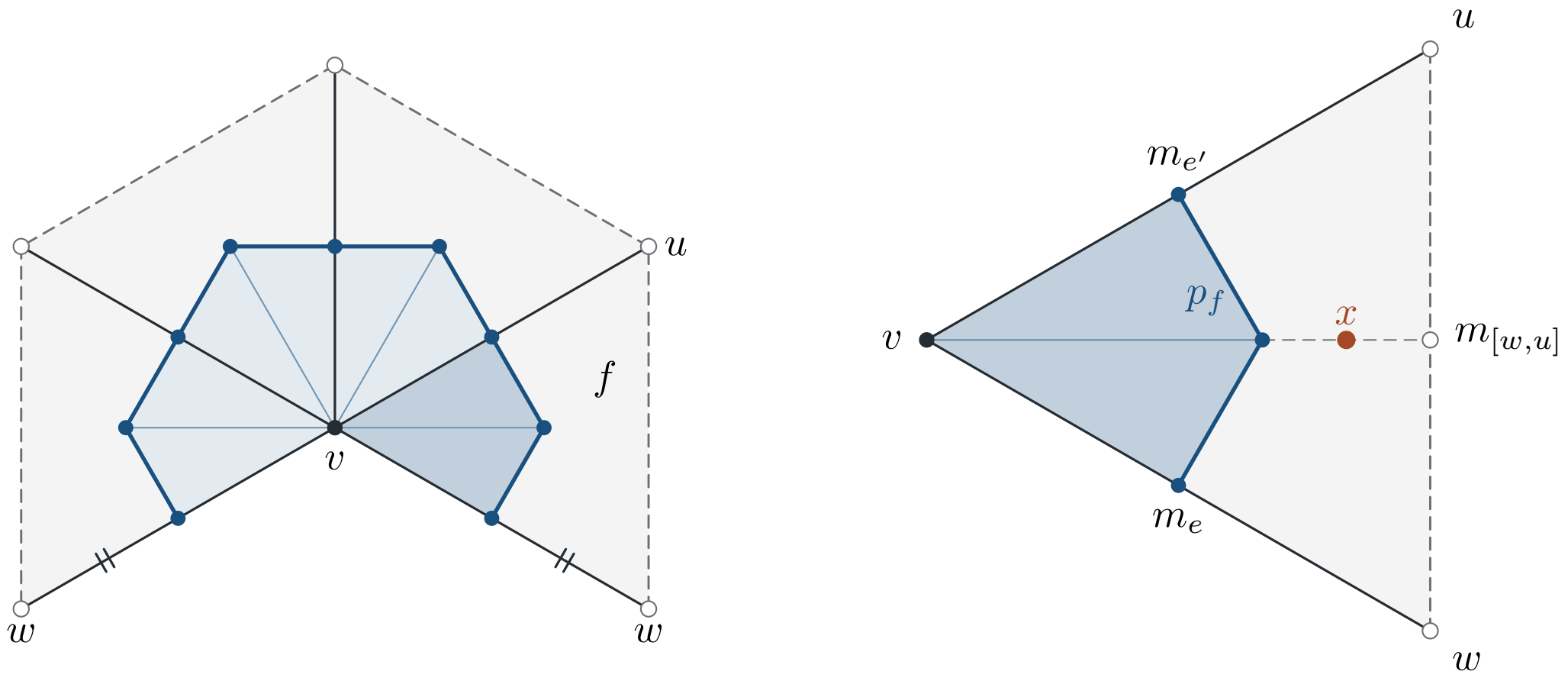

\paragraph{The open star and the dual polygon.}
The open star $\operatorname{st}^{\circ}_K(v)$ is the part of $|K|$ on which the barycentric coordinate at $v$ is positive. This star is the open cone on the link of $v$. Since the link is a circle, the star is an open disk. The test $U_v$ is the finite poset of simplices containing $v$. Its realization is the closed dual polygon in Figure~\ref{fig:stars}. As Figure~\ref{fig:open-star} illustrates,
\[
          |U_v|=v^\vee\ \subsetneq\ \operatorname{st}^{\circ}_K(v).
\]

Indeed, on each small triangle $[v<e<f]$ of the dual polygon, the barycentric coordinate at $v$ takes the values $1,1/2,1/3$ at $v,m_e,p_f$. It is affine and so is at least $1/3$ throughout the polygon. In Figure~\ref{fig:open-star}, $x$ is halfway from $p_f$ to the midpoint of the opposite edge $[w,u]$. Its coordinate at $v$ is $1/6$.

\paragraph{The angular scale at the vertex.}
Develop the incident triangles in positive order, starting at a chosen ray. The ray angle $\vartheta$ is defined modulo the sum $S_v$ of the corner angles. If $S_v>2\pi$, we continue counting angles even where the developed sectors overlap. To turn the circle of rays of length $S_v$ into the ordinary circle of directions, use the angular coordinate of Kn\"oppel, Crane, Pinkall and Schr\"oder \cite[\S6, (11)--(12)]{KCPS},
\begin{equation}\label{eq:rescale}
         s_v=\frac{2\pi}{S_v},\qquad \varphi=s_v\vartheta\pmod{2\pi}.
\end{equation}
For example, in Figure~\ref{fig:open-star} the total angle is $4\pi/3$. Thus $s_v=3/2$ and each angle $\pi/3$ at $v$ becomes $\pi/2$.

This choice is forced if we require an orientation-preserving homeomorphism of circles for which the new angular separation depends only on the developed separation. Indeed, choose a continuous lift $h\colon\RR\to\RR$ with $h(0)=0$ by choosing the angular origin in the target. Then $h(t+u)-h(t)=h(u)$ modulo $2\pi$ for $t,u\in\RR$. Continuity and the case $t=0$ give equality in $\RR$. Since $h(S_v)=2\pi$ by degree one, additivity and continuity give $h(t)=s_v t$.

\paragraph{Preserving rotations away from the vertex.}
At the vertex we have rescaled the angles between rays. At a point of the punctured star we need to preserve the angle between any two tangent vectors based at that point. Indeed, we want the change of coordinates to carry a rotation of a frame to a rotation through the same angle. An orientation-preserving conformal coordinate has this property. It sends a positive orthonormal frame to two positively oriented perpendicular vectors of equal length. Normalizing these vectors gives an equivariant map of frame circles.

Let $r$ be the distance from $v$ along a ray of developed angle $\vartheta$. Using $s_v=2\pi/S_v$ and the disk angle $\varphi=s_v\vartheta$ of \eqref{eq:rescale}, define
\begin{equation}\label{eq:frame}
        z_v(v)=0,\qquad z_v(r,\vartheta)=r^{s_v}e^{i\varphi}\quad(r>0).
\end{equation}
The two copies of the cut ray have angles $0$ and $S_v$. They map to the same ray since $s_v S_v=2\pi$. The angular map is a homeomorphism of circles, and $r\mapsto r^{s_v}$ is a homeomorphism of the radial half-line. Thus $z_v$ identifies the open star with a neighborhood of zero in $\mathbb C$.

The radial exponent in \eqref{eq:frame} ensures conformality on the punctured star. Around any point with $r>0$, choose a local oriented development with complex coordinate $\zeta=r e^{i\vartheta}$ and a continuous real branch of $\vartheta$. There $z_v=\zeta^{s_v}$ with this branch. It has a local holomorphic inverse given by the corresponding branch of $z_v^{1/s_v}$ and hence preserves oriented angles.

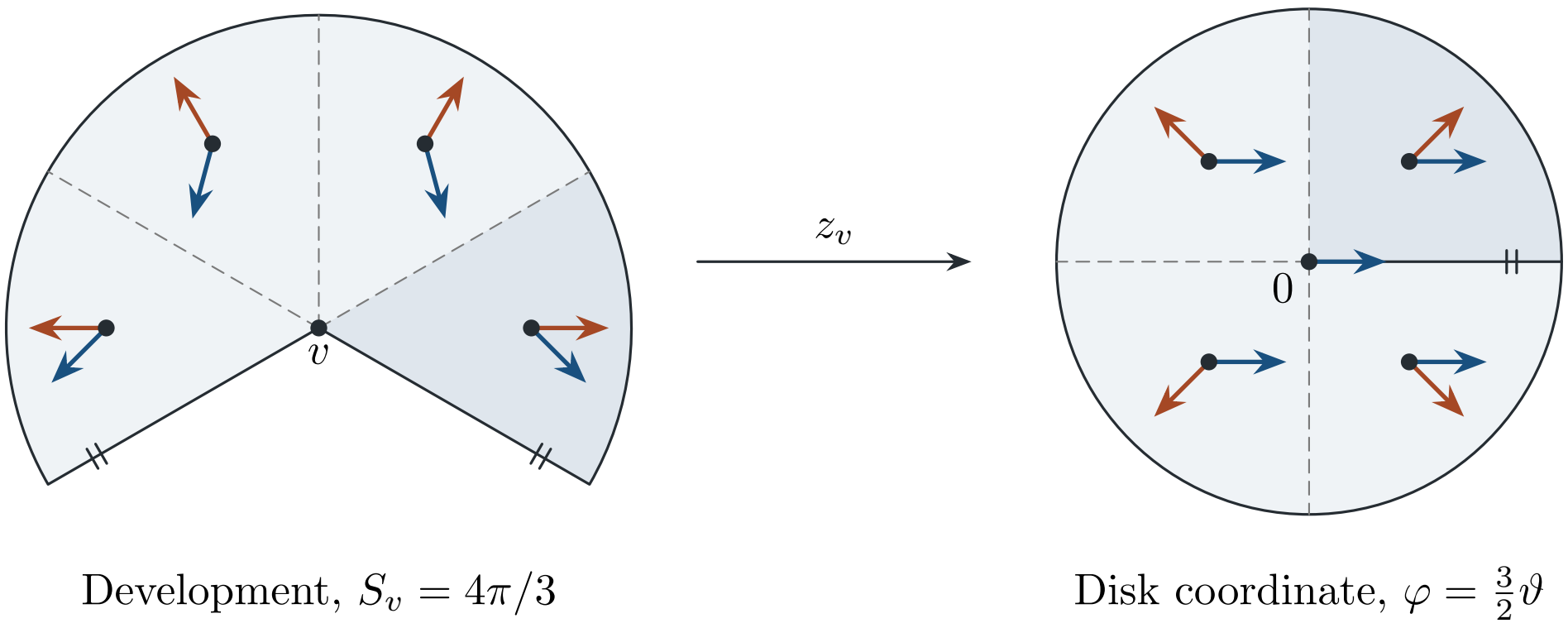
\begin{figure}[htb]
\centering
\begin{tikzpicture}[drawing]
  \begin{scope}[xshift=-3.95cm,yshift=-.53cm]
    \fill[flagblue!7] (0,0)--(-30:2.5)
      arc[start angle=-30,end angle=210,radius=2.5]--cycle;
    \fill[flagblue!14] (0,0)--(-30:2.5)
      arc[start angle=-30,end angle=30,radius=2.5]--cycle;
    \draw[outline] (0,0)--(-30:2.5)
      arc[start angle=-30,end angle=210,radius=2.5]--cycle;
    \foreach \a in {30,90,150}{\draw[guide] (0,0)--(\a:2.5);}
    \foreach \a in {-30,210}{
      \begin{scope}[rotate=\a]
        \draw[outline] (2.01,-.09)--(2.01,.09)
                       (2.09,-.09)--(2.09,.09);
      \end{scope}
    }
    \foreach \a/\phiangle in {0/45,60/135,120/225,180/315}{
      \draw[backward,->] (\a:1.70)--++(\a:.62);
      \draw[forward,->] (\a:1.70)--++({\a-\phiangle}:.62);
      \node[marking] at (\a:1.70) {};
    }
    \node[marking] at (0,0) {};
    \node[below] at (0,0) {$v$};
    \node at (0,-2.12) {Development, $S_v=4\pi/3$};
  \end{scope}
  \draw[outline,->] (-.92,0)--(1.27,0) node[midway,above] {$z_v$};
  \begin{scope}[xshift=3.97cm]
    \fill[flagblue!7] (0,0) circle (2.02);
    \fill[flagblue!14] (0,0)--(0:2.02)
      arc[start angle=0,end angle=90,radius=2.02]--cycle;
    \draw[outline] (0,0) circle (2.02);
    \foreach \a in {90,180,270}{\draw[guide] (0,0)--(\a:2.02);}
    \draw[outline] (0,0)--(0:2.02);
    \draw[outline] (1.58,-.09)--(1.58,.09) (1.66,-.09)--(1.66,.09);
    \foreach \a in {45,135,225,315}{
      \draw[backward,->] (\a:1.133)--++(\a:.62);
      \draw[forward,->] (\a:1.133)--++(.62,0);
      \node[marking] at (\a:1.133) {};
    }
    \draw[forward,->] (0,0)--(.62,0);
    \node[marking] at (0,0) {};
    \node at (-.21,-.21) {$0$};
    \node at (0,-2.65) {Disk coordinate, $\varphi=\tfrac32\vartheta$};
  \end{scope}
\end{tikzpicture}
\caption{The four sectors of Figure~\ref{fig:open-star} near $v$. The marked ray is the angular origin. Red arrows show radial directions and blue arrows the first directions of $\sigma_v$. The four sectors become quadrants. At each marked point away from the center the angle between the arrows is preserved.}
\label{fig:extend}
\end{figure}

\paragraph{A frame extending to the center.}
On the punctured star let $\sigma_{\mathrm{rad}}$ be the positive orthonormal frame whose first vector points radially outward. Its first direction in the $z_v$-plane is $e^{i\varphi}$ because $r^{s_v}$ increases along each ray. Since the coordinate preserves rotations, the frame
\begin{equation}\label{eq:extending-frame}
               \sigma_v=\sigma_{\mathrm{rad}}e^{-i\varphi}
\end{equation}
has constant first direction $1$ in that plane. It is this direction that extends across the center, as shown in Figure~\ref{fig:extend}.

\paragraph{The frame torsors on the face poset.}
At $v$ take the circle of directions at $0$ in the $z_v$-plane as the right $\mathrm{U}(1)$-torsor of frames and put $\sigma_v(v)=1$. At an edge $e$ or a face $f$ take the positive orthonormal frames of the flat tangent plane at $m_e$ or $p_f$, respectively. By Section~\ref{sec:trans} these torsors give a circle bundle $\operatorname{Fr}^+_\ell(P)\to P$ in $\mathbf H_{\mathrm{ord}}$.

The open star was used to construct directions continuously. The frame over $U_v$ consists of their values at just the points $v,m_e,p_f$ of Figure~\ref{fig:open-star}, for all incident edges and faces. The segments joining these points will determine the real one-form of the connection.

\subsection{From angular increments to the connection}\label{sec:reggedescent}

Fix a vertex $v$. In $\mathbf H_{\mathrm{ord}}$ we now have a frame $\sigma_v$ on the test $U_v$. We need a one-form $b_v\in\Omega^1(U_v)$ measuring the change of the coordinate angle of a parallel vector in this frame. There are three kinds of edges on which to define it.

\paragraph{The segment from $m_e$ to $p_f$.}
For a flag $[v<e<f]$ develop the sector of $f$ at $v$ in an oriented plane. At a point $q$ on the segment $m_ep_f$, the ray from $v$ to $q$ has two angular coordinates. Its developed angle $\vartheta(q)$ is measured modulo the total angle $S_v$. Its angle in the disk coordinate $z_v$ is $\varphi(q)=s_v\vartheta(q)$ modulo $2\pi$, with $s_v=2\pi/S_v$.

Choose a continuous real lift $\widetilde\vartheta$ of $\vartheta$ along this segment and put $\widetilde\varphi=s_v\widetilde\vartheta$. Such a lift exists because the segment is an interval. Define
\[
 \Delta_{m_e p_f}\vartheta =\widetilde\vartheta(p_f)-\widetilde\vartheta(m_e), \qquad \Delta_{m_e p_f}\varphi =\widetilde\varphi(p_f)-\widetilde\varphi(m_e).
\]
Changing the chosen angle at $m_e$ by a multiple of $S_v$ adds that same multiple along the entire segment, since two lifts differ continuously by an element of $S_v\ZZ$. Neither increment changes.

Orient the developed sector in the plane so that the ray to $m_e$ has argument $\widetilde\vartheta(m_e)$. Then the ray to $q$ has argument $\widetilde\vartheta(q)$. By \eqref{eq:extending-frame} the first vector of $\sigma_v$ makes the angle $\widetilde\vartheta(q)-\widetilde\varphi(q)$ with the reference axis. A parallel vector has constant planar angle $t\in\RR$. In the moving frame its coordinate angle has lift
\[
           t-\widetilde\vartheta(q)+\widetilde\varphi(q).
\]
The difference of its endpoint values gives the increment on $[e<f]$.

\paragraph{The two radial segments.}
Each of the paths $v\to m_e$ and $v\to p_f$ follows a single ray. As the distance $r$ varies through positive values along that ray, both angular coordinates stay fixed. Thus $\sigma_v$ is parallel there. At the endpoint $v$ we use the frame $\sigma_v(v)$ in the disk coordinate and extend transport by the same constant vector coordinates. This defines transport without assigning a polar angle to the origin. Altogether,
\begin{equation}\label{eq:b}
 \boxed{\begin{aligned} b_v[v<e]&=0,\qquad b_v[v<f]=0,\\
    b_v[e<f]&=\Delta_{m_e p_f}\varphi-\Delta_{m_e p_f}\vartheta\\
             &=(s_v-1)\Delta_{m_e p_f}\vartheta .
 \end{aligned}}
\end{equation}
A change of angular origin adds constants to the angles and leaves both increments unchanged. The radial values give the normalization of Lemma~\ref{lem:radial}.
\begin{remark}
On the punctured vertex star,formula~\eqref{eq:b} agrees with the classical Levi--Civita connection obtained from Cartan's first structure equation. Indeed, for the cone metric $g=dr^2+r^2d\vartheta^2$, consider the oriented orthonormal polar frame $(E_1,E_2)=(\partial_r,r^{-1}\partial_\vartheta)$ and its dual coframe $(\omega^1,\omega^2)=(dr,r\,d\vartheta)$. Let $A_{\mathrm{polar}}$ denote the $(1,2)$-entry of the Levi--Civita connection matrix in this polar frame, so that
\[
A_{\mathrm{polar}} :=\omega^1{}_2 =\langle\nabla E_2,E_1\rangle_g.
\]
Cartan's first structure equation
\[
d\omega^1+A_{\mathrm{polar}}\wedge\omega^2=0, \qquad d\omega^2-A_{\mathrm{polar}}\wedge\omega^1=0
\]
gives $A_{\mathrm{polar}}=-d\vartheta$. Rotating the polar frame by $-\varphi$ as in~\eqref{eq:extending-frame} yields
\[
A_{\sigma_v} =A_{\mathrm{polar}}+d\varphi =d\varphi-d\vartheta =(s_v-1)d\vartheta.
\]
Consequently, integrating along the oriented segment from $m_e$ to $p_f$ gives
\[
b_v[e<f] =\int_{m_e\to p_f}A_{\sigma_v} =(s_v-1)\Delta_{m_ep_f}\vartheta,
\]
while the radial integrals vanish since $A_{\sigma_v}(\partial_r)=0$. Transport at the cone point is understood through the radial extension specified above.
\end{remark}
\begin{example}[Angular increments on three cones]
For $S_v=2\pi$ we have $b_v=0$. In Figure~\ref{fig:extend}, $S_v=4\pi/3$ and $s_v-1=1/2$. As the ray turns through $\pi/3$ across a sector, the extending frame turns through $-\pi/6$ in the development. A parallel vector gains $\pi/6$ in this frame. For the cone of angle $\pi$ in Figure~\ref{fig:flat} the same ray increment gives a gain of $\pi/3$ since $s_v-1=1$.
\end{example}

\paragraph{The local connection.}
In $\mathbf H_{\mathrm{ord}}$, the class $[b_v]$ determines a right equivariant map over $U_v$ by \eqref{eq:action}. On a test $u\colon U\to U_v$, the value at a frame obtained by a rotation with angle $\phi\in\RR(U)$ is
\[
  (u^*\sigma_v)e^{i\phi}\longmapsto [u^*b_v-\dord\phi]\ \in\ \Omega^1_{\conn}(U).
\]
The brackets remove the ambiguity in \eqref{eq:periods}. We next check that these maps agree over the intersections of vertex stars.

\begin{proposition}[The discrete Levi--Civita connection]\label{prop:regge}
Let $(K,\ell)$ be a Regge surface with $K$ locally finite, oriented and without boundary. Let $P$ be the face poset of $K$. In $\mathbf H_{\mathrm{ord}}$, with the calculus \eqref{eq:dord} and exponential \eqref{eq:regexp}, the local forms \eqref{eq:b} in the frames $\sigma_v$ define a circle connection
\begin{equation}\label{eq:LCmap}
               \nabla^{\LC}_\ell\colon P\longrightarrow \Omega^1_{\conn}/\mathrm{U}(1)=\B \mathrm{U}(1)_{\conn} .
\end{equation}
Its torsor at $f$ is the circle of positive orthonormal frames of the Euclidean triangle $f$. Its transport along a dual edge is unfolding. The isomorphism class is independent of the angular origins at the vertices.
\end{proposition}
\begin{proof}
By Proposition~\ref{prop:local} we must check the frame law \eqref{eq:law} on the vertex cover of Section~\ref{sec:stars}. Let $e=[v,w]$ be an edge joining distinct vertices $v,w$ and let $f_-,f_+$ be its incident faces. The overlap of the two poset stars is the three-element test $U_e=\{e,f_-,f_+\}$. Its realization $|U_e|$ is the interval formed by the two segments from $m_e$ to $p_{f_-}$ and $p_{f_+}$.

Unfold the two faces into one oriented Euclidean plane. Along $|U_e|$ the first vector of each frame $\sigma_v,\sigma_w$ is a continuous map to the unit circle of this plane. Indeed, near $m_e$ one can measure the ray angle from $v$ continuously across the edge, so \eqref{eq:extending-frame} gives the same limit for $\sigma_v$ from either face. The argument at $w$ is identical.

Choose a real angle at $m_e$ for the rotation from $\sigma_v$ to $\sigma_w$. Since $|U_e|$ is an interval this choice extends uniquely to a continuous real angle $\widetilde\phi_{vw}\colon |U_e|\to\RR$ for that rotation. Evaluation at the three barycenters defines a function $\phi_{vw}\in\RR(U_e)$ by
\[
       \phi_{vw}(e)=\widetilde\phi_{vw}(m_e),\qquad \phi_{vw}(f_\pm)=\widetilde\phi_{vw}(p_{f_\pm}).
\]
Thus $\sigma_w=\sigma_v e^{i\phi_{vw}}$ on the test $U_e$.

On either segment $m_e p_f$ the coordinate angle of a parallel vector in $\sigma_w$ is its angle in $\sigma_v$ minus $\widetilde\phi_{vw}$ modulo $2\pi$. Choose continuous lifts of the two vector angles giving equality at $m_e$. The difference between the two expressions is continuous and lies in $2\pi\ZZ$, so equality holds on the entire segment. Taking increments gives
\begin{equation}\label{eq:gauge-overlap}
          b_w[e<f]=b_v[e<f]-\phi_{vw}(f)+\phi_{vw}(e).
\end{equation}
Thus $b_w-b_v=-\dord\phi_{vw}$ as real one-forms on $U_e$. Changing the continuous lift adds a common multiple of $2\pi$ at the three points. A pointwise lift on the poset can change by $2\pi z$ for any $z\colon U_e\to\ZZ$. In either case \eqref{eq:periods} gives the frame law \eqref{eq:law}.

On a triple intersection $U_f$ the rotations between three frames at $p_f$ satisfy the cocycle identity. Hence the local maps glue to an equivariant map $\operatorname{Fr}^+_\ell(P)\to\Omega^1_{\conn}$, giving \eqref{eq:LCmap}. Along each half of a dual edge, \eqref{eq:b} measures the angle of a vector constant in the unfolded plane. Composing at $m_e$ gives the unfolding transport. Changing an angular origin rotates the frame by a constant on its star. Its constant angle has zero differential. Thus \eqref{eq:law} identifies the local descriptions and gives the isomorphism.
\end{proof}

We call this extension of flat transport using \eqref{eq:rescale} the \emph{discrete Levi--Civita connection}. An orientation-preserving simplicial isometry preserves lengths, cyclic orders, midpoints and barycenters. Thus it preserves the increments \eqref{eq:b} and carries the connection to the corresponding one by independence of the origins.

\paragraph{The flat torus.}
On a periodic triangulation of $(\RR/\ZZ)^2$ let $\Delta x$ be the horizontal displacement of a lifted edge of the subdivision. For any $\lambda\in\RR$, $b=\lambda\,\Delta x$ has zero differential since displacements sum to zero around a triangle. Its holonomy around a horizontal generator is $e^{i\lambda}$, so distinct rotations give inequivalent flat connections. A constant planar frame descends through the translations of the torus. In that frame the metric selects $b=0$, with trivial holonomy.

\section{The common curvature formula}\label{sec:common}

Starting with the circle connection determined by each metric, we now apply the curvature morphism of \eqref{eq:intro-F}. We compute the resulting differential in a local frame. We then evaluate it on a positive orthonormal basis at a point or on the signed flags of a dual polygon.

\subsection{Curvature in local frames}\label{sec:evaluation}

Let $p\colon E\to X$ be the frame bundle in either topos. Choose a member $u\colon V\to X$ of a cover trivializing $E$ and a frame $\sigma\colon V\to E$ with $p\circ\sigma=u$. For $X=M$ take $V$ to be a coordinate patch. The image of $\sigma$ is already a real one-form $A_\sigma$ because $d\ker(\Exp)=0$. For $X=P$ take $V$ to be a vertex star $U_v$. On this test the class has a real representative $A_\sigma$ by \eqref{eq:periods}. In either case Proposition~\ref{prop:local} gives
\begin{equation}\label{eq:common}
        u^*(F_{(-)}\circ\nabla^{\LC})=dA_\sigma .
\end{equation}
The right side is independent of the frame and the representative. The table gives the two choices of calculus.
\begin{center}
\renewcommand{\arraystretch}{1.19}
\begin{tabular}{@{}lll@{}}
\toprule
 & \textbf{Riemannian surface} & \textbf{Regge surface}\\
\midrule
Surface object $X$ & Smooth plots in $M$ & Monotone maps into $P$\\
$\RR=\Omega^0$ & Smooth functions & All functions\\
$\Omega^1$ & Smooth one-forms & Real cochains on edges $[x<y]$\\
$\ker(\Exp)$ & $2\pi\cZ$ & $2\pi\sharp\cZ$\\
$\Omega^1_{\conn}$ & $\Omega^1$ & $\Omega^1/(2\pi d(\sharp\cZ))$\\
$d$ & Exterior derivative & Coboundary on flags\\
Local curvature & $\dsm A_\sigma$ & $\dord b_v$\\
\bottomrule
\end{tabular}
\end{center}

\begin{theorem}[Curvature of the oriented frame bundle]\label{th:smooth}
In $\mathbf H_{\mathrm{sm}}$ with the ordinary smooth calculus, the Levi--Civita connection $\nabla^{\LC}_g$ of an oriented Riemannian surface $(M,g)$ satisfies
\[
       F_{\nabla^{\LC}_g}=F_{(-)}\circ\nabla^{\LC}_g=K_g\,d\mu_g .
\]
\end{theorem}
\begin{proof}
Choose a positive orthonormal frame $\sigma=(E_1,E_2)$ on an open set of $M$. Put $A=A_\sigma$. By \eqref{eq:common} the curvature there is $\dsm A$. For vector fields $X,Y$ on this open set use the convention $R(X,Y)=[\nabla_X,\nabla_Y]-\nabla_{[X,Y]}$. Differentiate $\nabla_Y E_2=A(Y)E_1$ using \eqref{eq:metric-frame}. The terms $-A(X)A(Y)E_2$ cancel in the commutator, leaving
\[
 R(X,Y)E_2=\bigl(X(A(Y))-Y(A(X))-A([X,Y])\bigr)E_1 =(\dsm A)(X,Y)E_1 .
\]
By definition of the Gaussian curvature,
\[
  (\dsm A)(E_1,E_2)=\langle R(E_1,E_2)E_2,E_1\rangle_g=K_g .
\]
As $d\mu_g(E_1,E_2)=1$, we obtain $\dsm A=K_g\,d\mu_g$ in every frame. The identities glue on $M$.
\end{proof}

\paragraph{Curvature on one flag.}
In $\mathbf H_{\mathrm{ord}}$ write $F_\ell=F_{(-)}\circ\nabla^{\LC}_\ell$ for the curvature of \eqref{eq:LCmap}. In the frame $\sigma_v$, \eqref{eq:common} gives $F_\ell|_{U_v}=\dord b_v$. Thus \eqref{eq:flag} and the two zero radial entries of \eqref{eq:b} give
\begin{equation}\label{eq:oneflag}
 F_\ell[v<e<f]=(\dord b_v)[v<e<f]=b_v[e<f].
\end{equation}

The value on one flag may depend on the direction of the barycenter as seen from $v$. We will see why this dependence disappears when we evaluate $F_\ell$ on $v^\vee$.

\subsection{Evaluating the curvature on a dual polygon}\label{sec:dualchains}

The form $F_\ell$ assigns a real number to each increasing flag. To evaluate it on an oriented polygon, we need the sign of each flag in the subdivision. We determine those signs first.

Write $\sigma^\vee=|U_\sigma|$ for the dual cells of Example~\ref{ex:stars}. An oriented dual edge $c$ crosses a primal edge $e$ from the barycenter of $f_-$ to the barycenter of $f_+$ via $m_e$. Both flags of degree one in $U_e$ start at $e$. Thus the first segment of $c$ is traversed backwards in flag order. The subdivision map $\sd$ on oriented dual cells satisfies
\begin{equation}\label{eq:subedge}
          \sd(f^\vee)=[f],\qquad \sd(c)=[e<f_+]-[e<f_-] .
\end{equation}

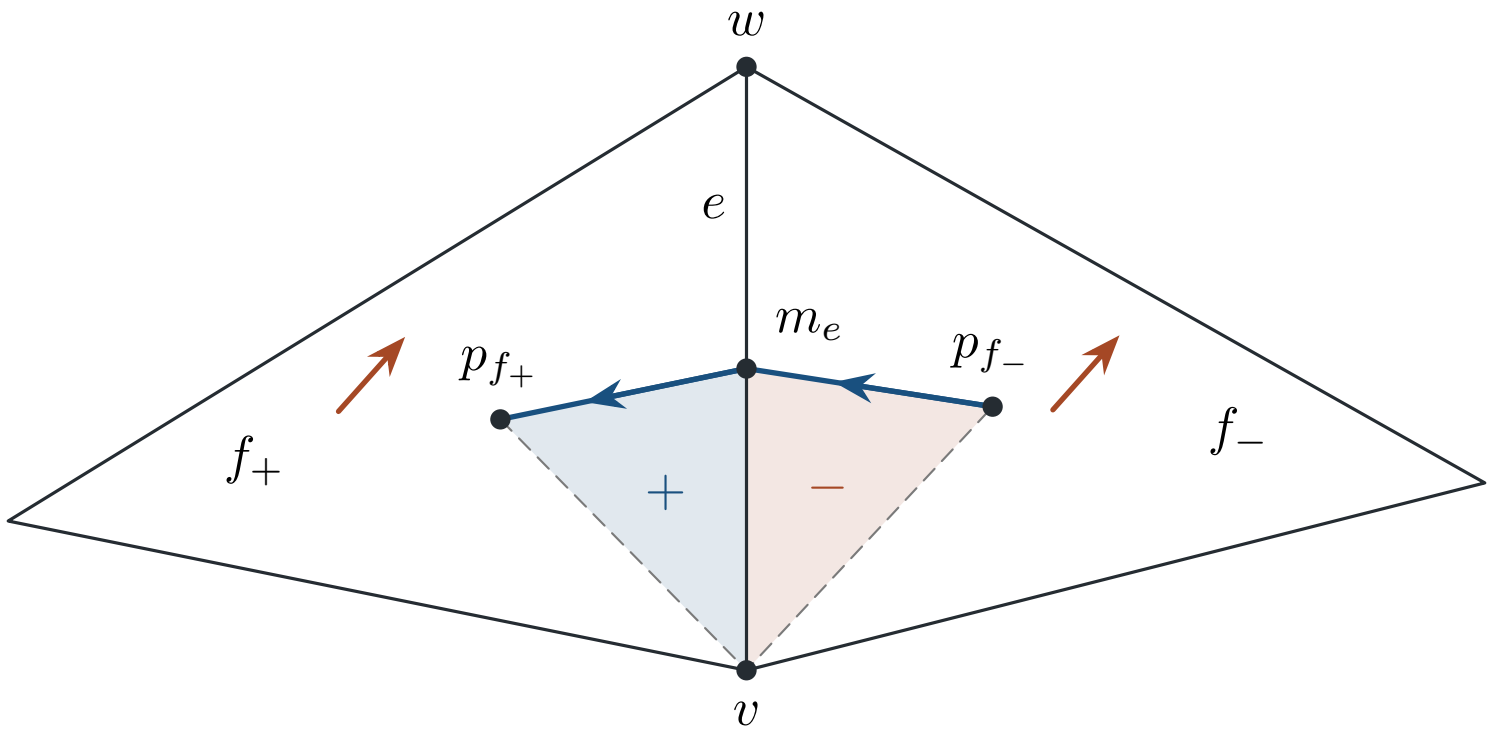
\begin{figure}[htb]
\centering
\begin{tikzpicture}[drawing,scale=1.05]
  \coordinate (v) at (0,-1.9);
  \coordinate (w) at (0,1.9);
  \coordinate (m) at (0,0);
  \coordinate (a) at (4.65,-.72);
  \coordinate (b) at (-4.65,-.96);
  \coordinate (pm) at (1.55,-.24);
  \coordinate (pp) at (-1.55,-.32);
  \fill[flagblue!13] (v)--(m)--(pp)--cycle;
  \fill[flagrust!13] (v)--(m)--(pm)--cycle;
  \draw[outline] (v)--(a)--(w)--(b)--cycle (v)--(w);
  \draw[guide] (pp)--(v)--(pm);
  \draw[forward] (pp)--(m)--(pm);
  \draw[forward,->] (pm)--(.55,-.085);
  \draw[forward,->] (m)--(-1.02,-.211);
  \node[marking,label=below:{$v$}] at (v) {};
  \node[marking,label=above:{$w$}] at (w) {};
  \node[marking,label=above right:{$m_e$}] at (m) {};
  \node[marking,label=above:{$p_{f_-}$}] at (pm) {};
  \node[marking,label=above:{$p_{f_+}$}] at (pp) {};
  \node at (3.1,-.4) {$f_-$};
  \node at (-3.1,-.58) {$f_+$};
  \node[negative] at (.51,-.75) {$-$};
  \node[positive] at (-.51,-.78) {$+$};
  \node[left] at (0,1.02) {$e$};
  \foreach \x/\y in {-2.57/-.27,1.93/-.26}{
    \draw[backward,->] (\x,\y)--++(.42,.47);
  }
\end{tikzpicture}
\caption{The blue path follows the positive boundary of $v^\vee$, keeping $v$ on its left. The two parallel arrows illustrate unfolding. The shaded flags contribute $[v<e<f_+]-[v<e<f_-]$ to the oriented dual face.}
\label{fig:subdivision}
\end{figure}

Give $v^\vee$ the surface orientation. For each positive boundary edge $c$ of $v^\vee$, take the cone from $v$ on the two terms of \eqref{eq:subedge}, as in Figure~\ref{fig:subdivision}. Thus
\begin{equation}\label{eq:subface}
     \sd(v^\vee)= \sum_{c\ \mathrm{in}\ \partial_\vee v^\vee} \bigl([v<e<f_+]-[v<e<f_-]\bigr).
\end{equation}
Here $\partial_\vee$ is the cellular boundary, and $e,f_-,f_+$ are determined by $c$. In the boundary of this sum the two copies of $[v<e]$ cancel for each $e$. The terms $[v<f]$ cancel between consecutive dual edges. The remaining terms give $\partial\sd(v^\vee)=\sd(\partial_\vee v^\vee)$. Likewise $\partial\sd(c)=[f_+]-[f_-]$. This proves that subdivision is a chain map in all degrees in use.

For a form $b$ on flags write $\sd^* b$ for the cochain on dual cells defined by evaluation on their signed subdivisions. Let $\ddual$ be the cellular coboundary, so that $(\ddual A)(v^\vee)=A(\partial_\vee v^\vee)$ for a one-cochain $A$. The chain calculation proves the local Stokes formula
\begin{equation}\label{eq:stokes}
             \sd^* \dord b=\ddual\sd^* b .
\end{equation}
All flags in $\sd(v^\vee)$ start at $v$. Pairing the flags with the same edge $e$ gives the cone on a dual edge as in \eqref{eq:subface}. Pairing those with the same final face $f$ gives the oriented corner in \eqref{eq:oriented-corner}.

\begin{example}[The six flags around a trivalent vertex]\label{ex:trivalent}
Let $e_1,e_2,e_3$ be the edges at $v$ in positive order and let $f_j$ be the face between $e_j$ and $e_{j+1}$, with indices read cyclically. The dual edge crossing $e_2$ is traversed from $p_{f_1}$ through $m_{e_2}$ to $p_{f_2}$. Its cone contributes $[v<e_2<f_2]-[v<e_2<f_1]$. Writing out all three edges and grouping the terms by face gives
\[
\begin{aligned}
  \sd(v^\vee)={}&[v<e_1<f_1]-[v<e_2<f_1]\\
                &{}+[v<e_2<f_2]-[v<e_3<f_2]\\
                &{}+[v<e_3<f_3]-[v<e_1<f_3].
\end{aligned}
\]
Each row is the oriented corner of one triangle. The two occurrences of each $e_j$ belong to different rows. They give the two halves of a single dual edge.
\end{example}

\subsection{The two flags at a corner}\label{sec:corner}

Fix a vertex $v$ and an incident face $f$. The orientation of the surface specifies the order of the two edges of $f$ at $v$. Label the other vertices $w,u$ so that $f=[v,w,u]$ is positive. The oriented boundary of $f$ leaves $v$ along $e=[v,w]$ and returns along $e'=[u,v]$. Thus the positive path along the part of $\partial v^\vee$ inside $f$ is
\[
                  m_e\longrightarrow p_f\longrightarrow m_{e'}.
\]
It keeps $v$ on its left. Its first segment follows $[e<f]$ and its second runs opposite to $[e'<f]$. Coning this path from $v$ gives the signed pair $[v<e<f]-[v<e'<f]$ of \eqref{eq:oriented-corner}. Reversing the path reverses both signs.

\paragraph{The angular increment across the corner.}
For a point $q$ on this path let $\vartheta(q)$ be the developed angle of the ray $vq$ in the oriented plane of $f$. As in Section~\ref{sec:reggedescent}, choose a continuous real lift along the path. Taking $vw$ as the angular origin gives $\vartheta(m_e)=0$ and $\vartheta(m_{e'})=\alpha_{f,v}$, the interior angle of $f$ at $v$. Adding the increments along the two segments gives
\[
 \begin{aligned}
 \Delta_{m_e p_f}\vartheta-\Delta_{m_{e'}p_f}\vartheta &=\bigl(\vartheta(p_f)-\vartheta(m_e)\bigr) -\bigl(\vartheta(p_f)-\vartheta(m_{e'})\bigr)\\
   &=\vartheta(m_{e'})-\vartheta(m_e)=\alpha_{f,v}.
 \end{aligned}
\]
The minus sign comes from the reversed second segment. Thus the intermediate angle at $p_f$ cancels. Recall from \eqref{eq:b} that $b_v$ multiplies each developed angular increment by $s_v-1$, where $s_v=2\pi/S_v$. Hence the value of the curvature form on the oriented corner is
\begin{equation}\label{eq:corner}
 \begin{aligned}
 F_\ell\bigl([v<e<f]-[v<e'<f]\bigr) &= b_v[e<f]-b_v[e'<f] \\
      &= (s_v-1)\alpha_{f,v}.
 \end{aligned}
\end{equation}
The first equality uses \eqref{eq:oneflag} on each flag. Only the two bounding rays enter the result.

\begin{example}[Unequal flags at a right angle]\label{ex:right}
Take a tetrahedron whose three edges at $v$ are pairwise perpendicular. Then $S_v=3\pi/2$ and $s_v=4/3$. In the face $f=[v,w,u]$ of Figure~\ref{fig:right}, the edges at $v$ have different lengths. The median from $v$ therefore does not bisect the angle. Write $\beta=\vartheta(p_f)$ for the angle from $vw$ to the barycentric ray $vp_f$.
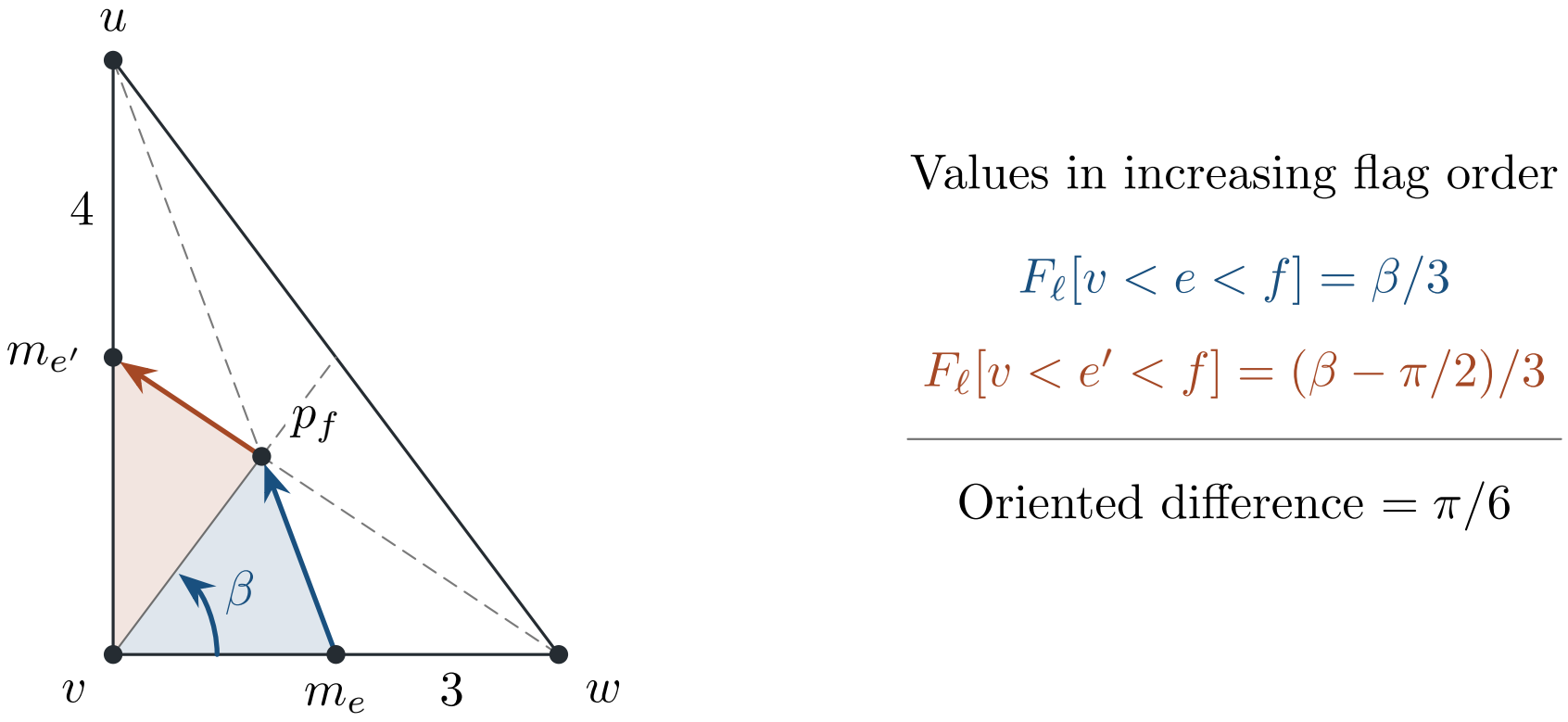
\begin{figure}[htb]
\centering
\begin{tikzpicture}[drawing,scale=1.06]
  \begin{scope}[xshift=-4.75cm]
    \coordinate (v) at (0,0); \coordinate (w) at (3,0);
    \coordinate (u) at (0,4); \coordinate (p) at (1,1.33333);
    \coordinate (m) at (1.5,0); \coordinate (n) at (0,2);
    \fill[flagblue!14] (v)--(m)--(p)--cycle;
    \fill[flagrust!14] (v)--(n)--(p)--cycle;
    \draw[outline] (v)--(w)--(u)--cycle;
    \draw[divide] (v)--(p);
    \draw[guide] (w)--(n) (u)--(m) (p)--(1.5,2);
    \draw[forward,->,shorten >=1.6pt] (m)--(p);
    \draw[backward,->,shorten >=1.6pt] (p)--(n);
    \draw[forward,->] (.7,0) arc[start angle=0,end angle=51,radius=.7];
    \node[positive] at (26:.95) {$\beta$};
    \node[marking,label=below left:{$v$}] at (v) {};
    \node[marking,label=below right:{$w$}] at (w) {};
    \node[marking,label=above:{$u$}] at (u) {};
    \node[marking] at (p) {};
    \node[fill=white,inner sep=1.2pt] at (1.37,1.55) {$p_f$};
    \node[marking,label=below:{$m_e$}] at (m) {};
    \node[marking,label=left:{$m_{e'}$}] at (n) {};
    \node[left] at (0,3) {$4$};
    \node[below] at (2.28,0) {$3$};
  \end{scope}
  \begin{scope}[xshift=2.8cm,yshift=2.16cm]
    \node at (0,1.06) {Values in increasing flag order};
    \node[positive] at (0,.36) {$F_\ell[v<e<f]=\beta/3$};
    \node[negative] at (0,-.27) {$F_\ell[v<e'<f]=(\beta-\pi/2)/3$};
    \draw[divide] (-2.2,-.71)--(2.2,-.71);
    \node at (0,-1.16) {Oriented difference $=\pi/6$};
  \end{scope}
\end{tikzpicture}
\caption{The arrows follow the positive boundary of the dual polygon at $v$ through one corner. The red arrow runs opposite to $[e'<f]$, so the second flag value on the right is subtracted.}
\label{fig:right}
\end{figure}

The two flag values have different absolute values. Their oriented difference is $\pi/6$, just as for each of the other two right angles at $v$ by \eqref{eq:corner}. The six signed flags of $v^\vee$ therefore give $\pi/2$.
\end{example}

\subsection{The angle deficit and the holonomy}\label{sec:dual}

On the star at $v$ put $A_v=\sd^*b_v$. The dual edge $c$ from $f_-^\vee$ to $f_+^\vee$ crosses $e$ by traversing $[e<f_-]$ backwards and $[e<f_+]$ forwards. By Proposition~\ref{prop:pair} its multiplier is $e^{i A_v(c)}$, where
\begin{equation}\label{eq:A}
           A_v(c)=b_v[e<f_+]-b_v[e<f_-].
\end{equation}
For the dual cell of $v$ define $F_{\Reg}(v^\vee)=F_\ell(\sd(v^\vee))$.

\begin{theorem}[Curvature at a vertex]\label{th:regge}
Under the hypotheses of Proposition~\ref{prop:regge}, the curvature of \eqref{eq:LCmap} on the positively oriented dual polygon of any vertex $v$ satisfies
\begin{equation}\label{eq:deficit}
 \boxed{\begin{aligned} F_{\Reg}(v^\vee) &=(\sd^*\dord b_v)(v^\vee)=(\ddual A_v)(v^\vee)\\
    &= A_v(\partial_\vee v^\vee) = 2\pi-\sum_{f\ni v}\alpha_{f,v}.
 \end{aligned}}
\end{equation}
Its holonomy around the positive boundary is $e^{i\varepsilon_v}$.
\end{theorem}
\begin{proof}
By \eqref{eq:oneflag}, $F_\ell|_{U_v}=\dord b_v$. The local Stokes formula \eqref{eq:stokes} (cf.~\cite[Sec.~IV, Eqs.~(4.11)--(4.12)]{Brewin1986}) gives the first line. Each incident face supplies one oriented corner in \eqref{eq:subface}. By \eqref{eq:corner} the two flags in that corner give the difference between its rescaled and developed angles. Hence the sum around $v$ is
\[
             \sum_{f\ni v}(s_v-1)\alpha_{f,v} =(s_v-1)S_v=2\pi-S_v .
\]
The full turn is the winding of the radial direction in the extending frame. This proves the equality with $\varepsilon_v$ in $\RR$. Exponentiating the boundary sum gives the product of the transport multipliers.
\end{proof}

\begin{example}[Equilateral stars]\label{ex:equilateral}
For $q$ equilateral corners at $v$ we have $S_v=q\pi/3$. The barycentric ray bisects each angle $\pi/3$, so each flag contributes $(s_v-1)\pi/6=\pi/q-\pi/6$ after applying its orientation sign. For $q=3$, as at a vertex of a regular tetrahedron, each of the six flags thus contributes $\pi/6$.
\begin{center}
\renewcommand{\arraystretch}{1.16}
\begin{tabular}{@{}ccccc@{}}
\toprule
$q$ & $S_v$ & $A_v(c)$ & $F_{\Reg}(v^\vee)$ & Holonomy\\
\midrule
$3$  & $\pi$    & $\pi/3$   & $\pi$     & $-1$\\
$4$  & $4\pi/3$ & $\pi/6$   & $2\pi/3$  & $e^{2\pi i/3}$\\
$6$  & $2\pi$   & $0$       & $0$       & $1$\\
$8$  & $8\pi/3$ & $-\pi/12$ & $-2\pi/3$ & $e^{-2\pi i/3}$\\
$12$ & $4\pi$   & $-\pi/6$  & $-2\pi$   & $1$\\
\bottomrule
\end{tabular}
\end{center}
The flat disk ($q=6$) and the cone of angle $4\pi$ ($q=12$) have identical holonomy and distinct real curvatures.
\end{example}

\begin{remark}[Dependence on the angular parametrization]\label{rem:param}
Suppose we use a different angular coordinate on the circle of rays, with an increasing lift $\psi\colon\RR\to\RR$ satisfying $\psi(\vartheta+S_v)=\psi(\vartheta)+2\pi$. Use it also for central directions and radial transport. Replacing $\varphi$ by $\psi$ in \eqref{eq:b} can change individual flag values. Their signed sum stays the same because the increments of $\psi$ still sum to $2\pi$.
\end{remark}

Both formulas in \eqref{eq:answers} therefore follow from \eqref{eq:common}. We evaluate the same local differential on a positive orthonormal basis in the smooth calculus and on an oriented dual polygon in the flag calculus.

\section{Unification of Gauss--Bonnet (future directions)}\label{sec:bonnet}

The common curvature formula raises a global question. For a closed oriented surface, can one deduce both Gauss--Bonnet formulas from the same statement about the class of the Levi--Civita connection? We outline the steps still needed.

\paragraph{The class of a curvature form.}
The exact sequence \eqref{eq:resolution} suggests a class map $\classR\colon\Omega^2_{\closed}\to\B^2\flat\RR$. One would first take the torsor of real local primitives of a closed form. Its structure group is $\Omega^1_{\closed}$. The obstruction to lifting this torsor along $-d\colon\RR\to\Omega^1_{\closed}$ would give its real class, with the sign of \eqref{eq:action}. For a connection $\nabla$ on $X$ one would then seek an integer cocycle $c(\nabla)\colon X\to\B^2\cZ$ and a homotopy $2\pi c(\nabla)\simeq\classR\circ F_\nabla$.

\paragraph{Comparison with Myers.}
Myers defines curvature as the projection of a pullback to the object of closed forms \cite[Definition~3.4.6]{Myers}. In his combinatorial example he works with symmetric simplicial homotopy types. Real cochains take the place of forms, and the alternating sum of face restrictions gives the differential. For codiscrete real coefficients the initial pullback requires a trivialization of the real cocycle's class. Myers then uses the codiscrete exponential sequence to replace this requirement by a lift of the class to integer coefficients \cite[\S3.5, pp.~43--45, especially (3.5.1)]{Myers}.

For each of the two calculi in this article we propose to prove an equivalence over $\Omega^2_{\closed}$
\[
    \Omega^1_{\conn}/\mathrm{U}(1) \ \simeq\ \B^2\cZ\times_{\B^2\flat\RR}\Omega^2_{\closed}.
\]
The maps into the base would be $\B^2(2\pi)$ and $\classR$. In each topos one would need to relate $\classR$ to the shape unit by proving that the induced map $\Shape\Omega^2_{\closed}\to\B^2\flat\RR$ is an equivalence. Since maps to discrete objects factor through shape, the proposed homotopy would give
\[
     [\classR\circ F_\nabla]=2\pi[c(\nabla)] \quad\text{in }H^2(\Pi X;\RR).
\]

\paragraph{The Euler class.}
For a closed oriented surface $\Sigma$ the next step is to identify $[c(\nabla^{\LC})]$ with $e(T\Sigma)$, the Euler class of its oriented tangent bundle. In the smooth case this requires matching our sign with the positive rotation convention for the Euler class \cite[Theorem~12.5 and \S14, p.~158]{MS}. For $\Sigma=|K|$ one would use the smooth structure given by the flat charts and the vertex coordinates \eqref{eq:frame}. The regular tetrahedron illustrates why the connection matters. Its torsor on $P$ has a global frame by Section~\ref{sec:trans}. If the resulting form class had a global representative $b$, the curvature $\dord b$ would sum to zero over the four dual polygons by \eqref{eq:stokes}, since each dual edge occurs twice with opposite orientations. Yet each polygon has curvature $\pi$ by Example~\ref{ex:equilateral}. The global frame on $P$ therefore gives no global real primitive.

\paragraph{The two Gauss--Bonnet formulas.}
Finally one would need to relate evaluation of the real class on the fundamental class to integration in the smooth calculus and to summation over oriented flags in the Regge calculus. The identity $\langle e(T\Sigma),[\Sigma]\rangle=\chi(\Sigma)$ \cite[Corollary~11.12]{MS} would then give both formulas,
\[
  \int_M K_g\,d\mu_g=2\pi\chi(M),\qquad \sum_{v\in K^{(0)}}\left(2\pi-\sum_{f\ni v}\alpha_{f,v}\right) =2\pi\chi(|K|).
\]
Here $K^{(0)}$ is the set of vertices of $K$, and $\chi$ denotes the Euler characteristic. Proving these global identifications is the goal of the proposed extension.

\appendix

\section{Cohesion of the test sites}\label{sec:sites}

We verify the criterion for cohesion used in Sections~\ref{sec:smooth} and~\ref{sec:stars}. Computing the shape of a smooth manifold will also give the smooth counterpart of the shape calculation \eqref{eq:Pshape} for the face poset.

\subsection{A criterion for cohesion}\label{sec:tests}

We give a sufficient criterion for cohesion, following Schreiber \cite[Definition~3.4.17 and Proposition~3.4.18]{Sch}. Let $\mathsf{Test}$ be a small ordinary category with finite products and a topology for which representables are sheaves. Write $*$ for its terminal test and $U(*)$ for the set of maps $*\to U$. Suppose that for every space $S$ the presheaves
\[
   U\longmapsto S,\qquad U\longmapsto\Map_{\mathsf{Spaces}}(U(*),S)
\]
are sheaves. We show that they give $\Disc S$ and $\coDisc S$, respectively, and that the sheaf $\infty$-topos is cohesive.

Since the terminal test represents the terminal sheaf, Yoneda gives $\Gamma X=X(*)$. A map from the constant presheaf on $S$ to $X$ is a map of spaces $S\to X(*)$. Indeed $*$ is initial in $\mathsf{Test}^{\mathrm{op}}$, so the limit of $X$ is $X(*)$. In the other direction a map from $X$ to the second presheaf is determined by $X(*)\to S$. Its component at $U$ evaluates a section of $X$ at every point $*\to U$ and then applies this map. Conversely, naturality at these points forces that formula. These arguments give the two adjunctions with $\Gamma$, since maps between sheaves are maps between their underlying presheaves. Equivalently the second construction is right Kan extension from the singleton subcategory on $*$, since the indexing category at $U$ is the discrete set of maps $*\to U$. Both constructions evaluate to $S$ at $*$ and hence are fully faithful.

Finally, mapping a presheaf into a constant presheaf amounts to mapping its colimit into the given space. Thus the left adjoint to $\Disc$ is
\[
             \Pi X=\operatorname*{colim}_{U\in\mathsf{Test}^{\mathrm{op}}}X(U).
\]
It preserves binary products. In fact the indexing category has binary coproducts. Its diagonal is cofinal since the category of cocones on a pair has their coproduct as initial object. Product with a fixed space is left adjoint to the corresponding mapping space functor, so it preserves colimits. We can therefore compute the product of two colimits by a colimit over pairs of indices, and then over the diagonal by cofinality. Along the diagonal we have the pointwise product, which computes the product of sheaves. The indexing category also has an initial object, so its classifying space is contractible and $\Pi$ preserves the terminal object. This proves cohesion. In particular $\Shape U\simeq *$ for each representable test $U$, since $\Map_{\mathbf H}(U,\Disc S)\simeq S$ for all $S$ by Yoneda.

\subsection{Smooth tests and the shape of a manifold}\label{sec:smooth-tests}

Products of convex tests are convex. For an open cover of a test, the sets of points form a surjective family. Its \v{C}ech diagram realizes to the set of points of the test, because the fiber at each point is the nerve of a nonempty set of choices of cover member with a unique arrow between any two choices. Mapping into $S$ turns this realization into descent for the second presheaf. For the constant presheaf, descent reduces to contractibility of the nerve of a convex cover. We explain this next, since the same argument computes the shape of $M$.

\paragraph{Open covers and the constant presheaf.}
We now work on the smooth site. We will use the same intersection diagram to check descent for constants and to compute the shape of a manifold. Let $(V_i)_{i\in I}$ be an open cover of a manifold $M$. For a nonempty finite subset $J\subseteq I$ put $V_J=\bigcap_{i\in J}V_i$. Retain the indices $J$ for which $V_J$ is nonempty, ordered by reverse inclusion. The maps in the diagram are inclusions of open sets.

First compute the colimit of the plot presheaves $V_J$ in presheaves of spaces. A plot $a\colon U\to M$ factors through $V_J$ precisely when every member indexed by $J$ contains its image. Each factorization is unique. Thus the diagram on $U$ splits over the set of plots into diagrams of points indexed by the possible $J$ for each $a$. If $a$ lands in some $V_i$, this indexing poset has contractible nerve. Indeed $J\mapsto J\cup\{i\}$ has natural maps to the identity and to the constant functor at $\{i\}$. If $a$ lands in no member, the indexing poset is empty. Hence the colimit consists of the plots landing in a single member of the cover. For a test $M$ this is its covering sieve.

We also need the colimit of the ordinary homotopy types $|V_J|$ in spaces. The inclusions induce an equivalence
\[
       \operatorname*{colim}_{J}|V_J|\xrightarrow{\ \sim\ }|M|.
\]
Indeed one can realize this diagram by attaching to each $x\in M$ the simplex of finite barycentric weights on the indices $i$ with $x\in V_i$. The chains of subsets $J$ give the barycentric subdivision of this simplex. The map above forgets the weights. A locally finite partition of unity subordinate to the cover gives a section. Linear interpolation from any choice of weights to those of the partition gives a homotopy over $M$. If every $V_J$ is contractible, replacing the diagram by points now identifies the nerve of the indexing poset with $|M|$, the good cover conclusion of \cite[Corollary~4G.3]{AT}.

Take $M$ to be a convex test and the $V_i$ convex. All the $V_J$ are tests. By the first calculation and Yoneda, mapping the covering sieve into the constant presheaf on $S$ gives the limit of the constant diagram on $S$. This is the space of maps from the nerve of the indexing poset to $S$. The second calculation shows that this nerve is contractible. Restriction from $M$ therefore gives an equivalence, which is the sheaf condition. This completes the proof of cohesion for $\mathbf H_{\mathrm{sm}}$.

\paragraph{The shape of a manifold.}
In sheaves, the colimit of the same diagram of $V_J$ is $M$. Indeed sheafification takes the presheaf colimit to the sheaf colimit. Every plot lands locally in cover members by continuity, so the inclusion of that presheaf into $M$ becomes an isomorphism. Consequently $\Pi M\simeq\operatorname*{colim}_J\Pi V_J$.

To compare this colimit with the one in spaces, express $M$ as the colimit of its plots $U\to M$ by Yoneda. Applying $\Pi$ replaces every test $U$ by a point. Each $|U|$ is contractible, so the plots give a natural comparison
\[
       \Pi M\simeq\operatorname*{colim}_{U\to M} |U| \longrightarrow |M|.
\]
It is an equivalence on convex tests. By the two colimit calculations it is then an equivalence on any Euclidean open set, using a convex cover. Finally each chart intersection of a manifold is an open subset of a chart. Applying the same argument to a chart cover gives $\Shape M\simeq\Disc(|M|)$.

\section{A chain-complex presentation on poset tests}\label{sec:chain}

We present \eqref{eq:quotient} by complexes of abelian sheaves and identify both projections, including the sign in the law for changes of frame. We then verify directly that the same complexes present the pullback square \eqref{eq:sch}.

\subsection{The quotient in terms of angles and rotations}

We work in the particular presheaf $\infty$-topos $\mathbf H_{\mathrm{ord}}$ of Section~\ref{sec:stars} with the pointwise exponential \eqref{eq:regexp} and the differential $d=\dord$ on increasing flags. On a test $U$, $\RR(U)$ consists of all real functions, $\cZ(U)=\ZZ$ and $(\sharp\cZ)(U)$ consists of all integer functions. The inclusion $\cZ\to\sharp\cZ$ sends an integer to the corresponding constant function.

The topology on the category of tests is trivial. Products, geometric realizations and pullbacks of presheaves are computed on every test. Thus a comparison that commutes with restriction and is an equivalence on each test is an equivalence in $\mathbf H_{\mathrm{ord}}$. On the surface $P$ we then use descent along the vertex cover of Section~\ref{sec:stars}.

\paragraph{Complexes and their points.}
We use homological degrees, decreasing from left to right and ending in degree zero. The notation $A[j]$ places an abelian group $A$ in degree $j$. These complexes present objects by the Dold--Kan correspondence \cite[Theorem~14.24.3]{Stacks}. Here is the explicit description needed in degrees zero through two. In a complex
\[
         C_2\xrightarrow{\partial_2}C_1 \xrightarrow{\partial_1}C_0
\]
the objects are elements $x$ of $C_0$. An element $a$ of $C_1$ gives an arrow $x\to x+\partial_1 a$. An element $z$ of $C_2$ gives a two-arrow from $a$ to $a+\partial_2 z$. Compositions add labels. Components, automorphisms up to two-arrows and automorphisms of the identity arrow are respectively $\operatorname{coker}\partial_1$, $\ker\partial_1/\operatorname{im} \partial_2$ and $\ker\partial_2$. These are precisely the three homology groups. Thus quasi-isomorphisms induce equivalences of the presented spaces. If $\partial_2$ is injective, then between two arrow labels there is at most one two-arrow. In that case we can use the ordinary groupoid with arrows taken modulo $\operatorname{im}\partial_2$. In particular $A[j]$ presents $\B^j A$, since it has just the specified group in degree $j$.

\paragraph{The action groupoid.}
By \eqref{eq:quotient}, objects on a test $U$ are classes $[b]\in\Omega^1_{\conn}(U)$. With a frame fixed on each of two trivial bundles, an isomorphism sends the source frame to the target frame rotated by $g=e^{i\phi}$. Equivariance in Proposition~\ref{prop:local} requires
\[
           [b]=[b']\cdot g=[b'-d\phi], \qquad\text{or equivalently}\qquad [b']=[b+d\phi].
\]
This is the arrow $[b']\cdot g\to[b']$ of Section~\ref{sec:connection}. Thus the sign is positive when we solve for the \emph{target} form of an isomorphism. Changing the frame of the \emph{same} connection uses $-\dlog$ in \eqref{eq:action}. The differential for arrows is therefore $\dlog$ from \eqref{eq:form-pushout}. We obtain the complex
\begin{equation}\label{eq:rotation-complex}
     \bigl[\,\mathrm{U}(1)\xrightarrow{\ \dlog\ } \Omega^1_{\conn}\,\bigr],\qquad \dlog(e^{i\phi})=[d\phi],
\end{equation}
in degrees one and zero. Indeed the formula for arrows agrees with the groupoid just described, and composition multiplies the rotations. Forgetting the form projects onto $\mathrm{U}(1)[1]$. The map to $\Omega^2_{\closed}[0]$ sends $[b]$ to $db$.

\paragraph{A presentation by real angles.}
We can work entirely with functions and real one-forms in the following three-term complex in degrees two, one and zero,

\begin{equation}\label{eq:deligne}
       \boxed{\bigl[\,\cZ\seqto[2\pi]\RR \seqto[d]\Omega^1\,\bigr].}
\end{equation}

The exponential and the quotient of one-forms give a comparison from \eqref{eq:deligne} to \eqref{eq:rotation-complex},
\[
 \begin{tikzcd}[column sep=4.25em,row sep=1.9em]
   \cZ\arrow[r,"2\pi"]\arrow[d]&
   \RR\arrow[r,"d"]\arrow[d,"\Exp"]&
   \Omega^1\arrow[d,"\rho"]\\
   0\arrow[r]&\mathrm{U}(1)\arrow[r,"\dlog"']&
   \Omega^1_{\conn}.
 \end{tikzcd}
\]
The left square commutes since $\Exp(2\pi n)=1$. The right square is \eqref{eq:form-pushout} with both horizontal maps negated, so $\dlog\circ\Exp=\rho\circ d$. The comparison is onto in each degree on every test. In degree zero this follows from \eqref{eq:periods}, and in degree one from \eqref{eq:regexp}. Its kernel is
\[
  \bigl[\,\cZ\seqto[2\pi]2\pi\sharp\cZ \seqto[d]2\pi d(\sharp\cZ)\,\bigr].
\]
It is exact. Indeed, on a test with minimum $o$ a function $z$ with $dz=0$ satisfies $z(x)=z(o)$ for every element $x$. Thus the kernel of the second map consists precisely of constant periods. The first map is injective and the second is surjective onto its image by definition. The comparison is therefore a quasi-isomorphism. This proves directly that \eqref{eq:deligne} presents the homotopy quotient.

\paragraph{The projections.}
The underlying circle torsor is obtained by applying $\Exp$ in degree one and sending the other degrees to zero in $\mathrm{U}(1)[1]$. The construction of a connection from its form and the curvature of that connection are presented by
\begin{equation}\label{eq:chain-triangle}
  \Omega^1[0]\longrightarrow \bigl[\,\cZ\seqto[2\pi]\RR\seqto[d]\Omega^1\,\bigr] \longrightarrow\Omega^2_{\closed}[0].
\end{equation}
The first map includes $b$ in degree zero. The comparison sends it to the class of $b$, exactly the framed object of \eqref{eq:triangle}. The second map sends $b$ to $db$ and vanishes on positive degrees. It is a chain map by $d^2=0$.

\paragraph{The interval and the vertex star.}
For example, take the three-element test $U_e$ of Example~\ref{ex:stars}. Write a one-form as the ordered pair of its values on $[e<f_-]$ and $[e<f_+]$. For any $a_-,a_+\in\RR$ the function with values $0,a_-,a_+$ at $e,f_-,f_+$ gives an arrow from $(0,0)$ to $(a_-,a_+)$ in \eqref{eq:deligne}. An automorphism of $(0,0)$ is a constant angle modulo $2\pi\ZZ$. Thus on this interval the groupoid of connections has one isomorphism class and automorphism group $\mathrm{U}(1)$.

On $U_v$ take the one-form $b$ following Corollary~\ref{cor:full-turn}, whose sole nonzero entry is $b[e<f_+]=2\pi$. Its transport agrees with that of the zero form. An arrow from zero to $b$ in \eqref{eq:deligne} would give $b=d\phi$ and hence $db=0$, contradicting $(db)[v<e<f_+]=2\pi$. Restriction to $U_e$ removes this flag and gives the arrow with $a_-=0$ and $a_+=2\pi$ above.

\subsection{The universal curvature characteristic}

We now verify that the pullback presentation in Proposition~\ref{prop:schreiber} gives the same complex. To do so, we present the map $\theta_{\B \mathrm{U}(1)}$ and the chosen form map $\iota$ into its target. We choose complexes in which their ordinary pullback is \eqref{eq:deligne}, then check the homotopy pullback property. Write $\widetilde{\mathcal D}_{\Reg}$ and $\widetilde{\mathcal R}_{\Reg}$ for the top and bottom rows, respectively, and $\widetilde\kappa$ for the vertical map in
\begin{equation}\label{eq:complexes}
\begin{tikzcd}[column sep=5.4em,row sep=3.2em]
 \sharp\cZ
   \arrow[r,"{z\mapsto(2\pi z,\,2\pi dz)}"]
   \arrow[d,"{z\mapsto-[z]}"']&
 \RR\oplus\Omega^1
   \arrow[r,"{(\phi,a)\mapsto d\phi-a}"]
   \arrow[d,"{(\phi,a)\mapsto-a}"]&
 \Omega^1\arrow[d,"{b\mapsto db}"]\\
 \sharp\cZ/\cZ\arrow[r,"2\pi d"']&
 \Omega^1\arrow[r,"d"']&\Omega^2_{\closed}.
\end{tikzcd}
\end{equation}
In this diagram $dz$ uses the inclusion of integer functions in real functions. In the bottom row $2\pi d$ is defined on the quotient because the differential kills the constant integers. Both rows are complexes, since $d(2\pi z)-2\pi dz=0$ in the first row and $d^2=0$ in the second. Both composites of the left square send $z$ to $-2\pi dz$, while both composites on the right send $(\phi,a)$ to $-da$.

\paragraph{Identification of the top row.}
On a test the degree-two differential is injective. Hence we may take the groupoid with arrows labelled by $(\phi,a)$ modulo $(2\pi z,2\pi dz)$. Every object $b$ is reached from $0$ by $(0,-b)$. The full subgroupoid on $0$ is therefore equivalent to the entire groupoid. Its automorphisms are pairs $(\phi,d\phi)$ modulo those same changes. The map to $e^{i\phi}$ identifies them with $\mathrm{U}(1)(U)$ by \eqref{eq:regexp}. This proves that the top row presents $\B \mathrm{U}(1)$. The inclusion of the full subgroupoid is natural in $U$ because $0$ is preserved by restriction.

\paragraph{Identification of the bottom row.}
A function with zero order differential is constant on a test by Lemma~\ref{lem:order-exact}. Thus the degree-two differential is injective after dividing by $\cZ$. Every object $F$ is reached from zero because closed two-forms have primitives on a test. The arrows from zero to $F$ are classes
\[
             [b]\pmod{2\pi d(\sharp\cZ)(U)},\qquad db=F .
\]
At $F=0$ these classes form $(\mathrm{U}(1)/\flat \mathrm{U}(1))(U)$, by Lemma~\ref{lem:circle-primitives}, which sends $[e^{i\phi}]$ to $[-d\phi]$. Thus the full subgroupoid on zero presents $\B(\mathrm{U}(1)/\flat \mathrm{U}(1))\simeq\bdR\B^2\mathrm{U}(1)$ by \eqref{eq:universal}. Again its inclusion is natural.

\paragraph{Identification of the two maps.}
The vertical map sends the base object to the base object. On the automorphisms just computed, it sends $(\phi,d\phi)$ to $-d\phi$. Under the two identifications this is precisely $e^{i\phi}\mapsto[e^{i\phi}]$. Since the full subgroupoids on zero are equivalent to their respective rows, this calculation identifies $\widetilde\kappa$ with the delooped quotient $\theta_{\B \mathrm{U}(1)}$ in \eqref{eq:universal}.

The other map into the bottom row is the degree-zero inclusion of $\Omega^2_{\closed}[0]$. Its value at $F$ has as paths from zero the classes of primitives just computed. Composition adds a closed class, so their action is the translation action of \eqref{eq:circle-primitives}. The classifying property of that torsor therefore identifies this inclusion with $\iota$.

\paragraph{The pullback square.}
We obtain the diagram of complexes
\begin{equation}\label{eq:chain-square}
\begin{tikzcd}[column sep=5.5em,row sep=3em]
 {\bigl[\cZ\seqto[2\pi]\RR
                       \seqto[d]\Omega^1\bigr]}
    \arrow[r,"{b\mapsto db}"]\arrow[d]
    \arrow[dr,phantom,"\lrcorner",very near start]&
      \Omega^2_{\closed}[0]\arrow[d,hook]\\
 \widetilde{\mathcal D}_{\Reg}
                \arrow[r,"\widetilde\kappa"']&
 \widetilde{\mathcal R}_{\Reg}.
\end{tikzcd}
\end{equation}
To calculate the ordinary pullback in degree two, observe that the kernel of $z\mapsto-[z]$ is $\cZ$. In degree one the condition $-a=0$ leaves exactly $(\phi,0)$. In degree zero a pair $(b,F)$ must satisfy $F=db$, so it is determined by $b$. Restricting the differentials of the top row of \eqref{eq:complexes} gives $2\pi$ and $d$, precisely the two differentials in \eqref{eq:deligne}.

An ordinary pullback of complexes need not by itself present a homotopy pullback. To verify it here, work with the groupoids on each test just computed. An object of the homotopy pullback consists of $b$, $F$ and an arrow $[u]$ from $db$ to $F$. Thus $F=db+du$. The arrow $(0,-u)$ in the top row takes $b$ to $b+u$ and maps to $[u]$ under the vertical map. Hence the given object is isomorphic to one with $F=d(b+u)$ and identity comparison. This proves essential surjectivity of the comparison from the ordinary pullback.

Between two objects with identity comparison an arrow $(\phi,a)$ must satisfy $[-a]=0$, so $a=2\pi dz$ for some integer function $z$. Subtracting $(2\pi z,2\pi dz)$ replaces it by $(\phi-2\pi z,0)$. Two such representatives differ by $2\pi$ times an integer function of zero differential, hence by $2\pi\cZ$. This is exactly the set of arrows of \eqref{eq:deligne}, proving full faithfulness. All the comparison maps commute with restriction, so the testwise equivalences prove the assertion in $\mathbf H_{\mathrm{ord}}$.

Thus the square presents \eqref{eq:sch} with the same curvature map as \eqref{eq:chain-triangle}. In particular on each vertex star its degree-zero input is $b_v$ from \eqref{eq:b}. On an overlap the arrow from $b_v$ to $b_w$ is represented by $-\phi_{vw}$ by \eqref{eq:gauge-overlap}. The arrow identifies the two differentials, which consequently give the global curvature of Proposition~\ref{prop:regge}.
\section*{AI Disclosure}

The research questions, central mathematical ideas, and overall conceptual framework were developed by the authors. Generative AI tools, including ChatGPT (OpenAI), were extensively used to assist with technical derivations, proof construction and refinement, and manuscript preparation. The authors take full responsibility for the mathematical content and correctness of this work.

\bigskip
\begin{samepage}
\noindent\textit{Yuyue Chen}\par
\noindent Universiti Sains Malaysia, Malaysia.\par
\noindent Email: \href{mailto:yuyuechen@student.usm.my}
{\texttt{yuyuechen@student.usm.my}}\par

\medskip

\noindent\textit{Jinyi Wang}\par
\noindent Qiuzhen College, Tsinghua University, China.\par
\noindent Email: \href{mailto:wangjiny24@mails.tsinghua.edu.cn}
{\texttt{wangjiny24@mails.tsinghua.edu.cn}}\par
\end{samepage}

\end{document}